\documentclass[12pt]{amsart}
\usepackage{amssymb,amscd,amsthm,amsmath,color, xcolor, xypic, hyperref}
\newcommand{\PP}{\mathbb{P}}

\newcommand{\CC}{\mathbb{C}}

\newcommand{\bG}{\mathbb{G}}

\DeclareMathOperator{\Gr}{Gr}

\newcommand{\Sym}{\operatorname{Sym}}
\newcommand{\defi}[1]{\textsf{#1}}

\theoremstyle{plain}
\newtheorem{lemma}{Lemma}[section]
\newtheorem*{theorem*}{Theorem}
\newtheorem*{lemma*}{Lemma}
\newtheorem*{proposition*}{Proposition}
\newtheorem*{conjecture*}{Conjecture}
\newtheorem*{corollary*}{Corollary}
\newtheorem*{problem*}{Problem}
\newtheorem{theorem}[lemma]{Theorem}

\newtheorem{corollary}[lemma]{Corollary}
\newtheorem{proposition}[lemma]{Proposition}

\newtheorem{problem}[lemma]{Problem}

\theoremstyle{definition}
\newtheorem{definition}[lemma]{Definition}
\newtheorem{example}[lemma]{Example}
\newtheorem{remark}[lemma]{Remark}

\newtheorem{construction}[lemma]{Construction}

\begin{document}

\title{Morin's theorem on linear spaces}
\author[I. Coskun]{Izzet Coskun}
\address{Department of Mathematics, Statistics and CS \\University of Illinois Chicago, Chicago, IL 60607}
\email{icoskun@uic.edu}

\author[E. Riedl]{Eric Riedl}
\address{Department of Mathematics \\ University of Notre Dame, Notre Dame, IN 46556}
\email{ebriedl@nd.edu}


\begin{abstract}
In this paper, we study families of $k$-planes in $\PP^n$ such that any two members intersect in a linear space of dimension at least $j$. We construct examples of such families and give an account of the celebrated theorem of Morin which classifies all maximal families of incident planes in $\PP^n$. We provide several generalizations of Morin's theorem to higher-dimensional linear spaces, and obtain structural and numerical constraints on maximal intersecting families.
\end{abstract}

\maketitle

\section{Introduction}

We study families of pairwise incident linear spaces in complex projective space. Our starting point is Morin's
classification of intersecting planes. In a 1930 paper, Morin
\cite{morin} proved that an irreducible family of pairwise intersecting
planes in $\PP^n$ is contained in one of the following
six families:
\begin{enumerate}
    \item the planes containing a fixed point;
    \item the planes meeting a fixed plane in dimension at least one;
    \item the planes contained in a fixed $\PP^4$;
    \item one connected component of the family of planes on a smooth
    quadric fourfold in $\PP^5$;
    \item the tangent planes to a Veronese surface in $\PP^5$;
    \item the planes spanned by conics on a Veronese surface in $\PP^5$.
\end{enumerate}

This paper celebrates Morin's theorem 96 years after its
publication. We give an exposition of Morin's proof in modern mathematical language (and in English) and refer the reader  to \cite{beauville, ogrady} for applications of the theorem. We use techniques initiated by Morin to investigate analogous questions for linear spaces of higher
dimension.  Throughout the paper, we work over $\mathbb C$.  The basic question is the following.

\begin{problem}\label{prob-main}
Classify the irreducible families of $k$-planes in $\PP^n$ such that
any two members intersect in a linear space of dimension at least $j$.
\end{problem}

We introduce the terminology maximal, non-extendable and absolutely maximal for families of linear spaces (see \S \ref{sec-basic}).  These notions were implicit in Morin's original paper and are sometimes conflated in the literature. We approach Problem \ref{prob-main} by classifying maximal families. In general, it is difficult to prove the maximality of a given family. In \S \ref{sec-examples}, we develop a large range of examples and construction methods and prove maximality for many of these examples. These examples show that the
higher-dimensional problem encompasses substantially more geometry than
the six families in Morin's theorem.

 The classification of linear spaces that pairwise intersect in a hyperplane is easy and classical (see Proposition \ref{prop-intersectk1}).  Morin extended this classification to $k$-planes whose pairwise intersections have dimension at least $k-2$ \cite{morin2}. In \S \ref{sec-kk2}, we recall this classification (see Theorem \ref{thm-intersectingk2}).

For general $j$, our structural results are expressed in terms of
containing families. If $B\subset\bG(t,n)$ and $0\leq s\leq n-t$,
write
\[
C_{s,n}(B)
=\{P\in\bG(t+s,n):R\subset P\text{ for some }R\in B\}.
\]
Thus $C_{s,n}(B)$ consists of all $(t+s)$-planes containing a member
of $B$. 

\begin{theorem}[See \S\ref{sec-higherdim}]
\label{thm-intro-reduction}
Let $Y\subset\bG(k,n)$ be a maximal family whose
general members meet in exactly a $j$-plane. Then at least one of the
following holds:
\begin{enumerate}
    \item There are an integer $j\leq t<k$ and an irreducible family
    $B\subset\bG(t,n)$ whose members pairwise intersect in dimension
    at least $j$, such that
    \[
    Y=C_{k-t,n}(B).
    \]
    \item The members of $Y$ span a $\PP^N$ satisfying
    \[
    N\leq k+\frac{(k-j)(k-j+1)}2
    \quad \mbox{and} \quad
    \dim Y\leq(k+1)(k-j).
    \]
\end{enumerate}
\end{theorem}
Examples show that these bounds are sharp. In particular, when two general members meet at a point, a maximal
family either is a containing family of smaller intersecting linear
spaces or satisfies
\[
N\leq\frac{k(k+3)}2,
\qquad
\dim Y\leq k(k+1)
\]
(Theorem~\ref{thm-highdimintersect}). This gives an inductive approach
to families whose dimension, or whose ambient span, exceeds these
bounds. For example, a maximal family of $3$-planes with general
intersection a point is the containing family of one of Morin's
plane families whenever its dimension is greater than $12$ or its
span has dimension greater than $9$.

We also get a sharp bound for the dimension of every irreducible family of $k$-planes whose  general members meet in exactly a $j$-plane.

\begin{theorem}[See Theorem~\ref{thm-global-intersection-dimension}]
\label{thm-intro-global-bound}
Let $Y\subset\bG(k,n)$ be a closed irreducible family whose general
members meet in exactly a $j$-plane, where $0\leq j<k$. Then
\[
\dim Y\leq(k-j)\max\{n-k,k+1\}.
\]
If $n>2k+1$, equality holds precisely for the family of all $k$-planes
containing a fixed $j$-plane. If $n<2k+1$, equality holds precisely
for the family of all $k$-planes contained in a fixed $\PP^{2k-j}$.
\end{theorem}

The two extremal families have dimensions $(k-j)(n-k)$ and
$(k+1)(k-j)$, respectively, and both attain the bound when
$n=2k+1$. 

\subsection*{Clustered families}

Finally, we apply this incidence perspective to the clustered families
introduced in \cite{crclustered}. For an irreducible family
$B\subset\bG(k,n)$, set $B_i=C_{i,n}(B)$, with $B_0=B$.
The family $B$ is \emph{$j$-clustered} if
\[
\operatorname{codim}_{\bG(k+1,n)}B_1
=\operatorname{codim}_{\bG(k,n)}B-j.
\]
We show that two successive codimension drops of the same size force
the family to arise from a family of smaller dimensional linear spaces.

\begin{theorem}[See Theorem~\ref{thm-successive-clustering}]
\label{thm-intro-clustered}
Let $k\leq n-2$ and $1\leq j\leq k+1$. Suppose that
$B\subset\bG(k,n)$ is irreducible and both $B$ and $B_1$ are
$j$-clustered. Then there is a closed irreducible family
$\Gamma\subset\bG(j-1,n)$ such that
\[
B=C_{k-j+1,n}(\Gamma),
\qquad
\dim\Gamma
=j(n-k)-\operatorname{codim}_{\bG(k,n)}B.
\]
A general member of $B_2$ contains only finitely many members of
$\Gamma$. Conversely, if $B$ is a containing family of this form for which $B_2$ contains only finitely many members of $\Gamma$, then $B$ and $B_1$ are $j$-clustered. 
\end{theorem}

\subsection*{Outline}

In \S\ref{sec-basic}, we develop the basic properties of intersecting
families, including transversal loci, duality, and the behavior of
maximality under linear embedding of the ambient space in a larger projective space.
Section~\ref{sec-examples} presents the examples and construction
methods, together with criteria and proofs of absolute maximality.
In \S\ref{sec-morin}, we give an exposition of Morin's theorem and
its proof. Section~\ref{sec-kk2} classifies maximal families of
$k$-planes intersecting in $(k-2)$-planes and proves Theorem \ref{thm-intersectingk2}. In \S\ref{sec-higherdim}, we develop structural results for families of higher-dimensional linear spaces (see Theorem \ref{thm-full-intersection-span}) and prove dimension bounds on such families. Finally, in \S\ref{sec-clustered}
we study clustered families and prove Theorem \ref{thm-successive-clustering}.

\subsection*{Acknowledgments}

We thank Brian Lehmann and Roya Beheshti for helpful conversations.
Izzet Coskun was partially supported by NSF grant DMS-2200684 and
the Simons Foundation Travel Support for Mathematicians Award
SFI-MPS-TSM-00013580. Eric Riedl was supported by NSF CAREER grant
DMS-1945944 and Simons Foundation grants 00011850 and 00013673.

\subsection*{AI disclosure} We first started working on this paper in 2022. We used an old version of ChatGPT to help us translate Morin's original paper from Italian into English. We also used ChatGPT to proofread our paper several times. During this process, it suggested the new examples in Proposition \ref{prop-segre-veronese-intersect} and Example \ref{ex-tangentsegre}, it improved the bound in Proposition \ref{prop-tangentgrassmannian} from $n\geq 6$ to the sharp bound $n \geq 5$, and suggested many corrections and simplifications, which we have implemented. The paper was written by the authors, who remain responsible for its content.

\section{Basic properties of intersecting families}\label{sec-basic}

In this section, we introduce intersecting families and their basic properties.

\subsection{Main definitions and basic properties}

Let $k<n$ be positive integers. Let $\bG(k,n)$ denote the Grassmannian
parameterizing $k$-dimensional projective linear spaces in $\PP^n$.
By a family in $\bG(k,n)$ we mean a locally closed subvariety.

\begin{definition}
Let $0\leq j<k$ be integers. A family
$Y\subset \bG(k,n)$ is a \defi{family intersecting in $j$-planes},
or simply a \defi{$j$-intersecting family}, if
\[
\dim(P\cap Q)\geq j
\]
for every $P,Q\in Y$. When $j=0$, we simply say that the family is
\defi{intersecting}.
\end{definition}

\begin{remark}\label{rem-trivialrange}
Any two $k$-planes in $\PP^n$ intersect in dimension at least $2k-n$.
Hence, if $n\leq 2k-j$,
then $\bG(k,n)$ itself is a family of $k$-planes intersecting in
$j$-planes. In particular, $\bG(k,n)$ is the unique maximal family in
this range. Thus, the classification problem is only interesting when
$n>2k-j$. We will usually work in this range.
\end{remark}

\begin{remark}\label{rem-generic-intersection}
The function $(P,Q)\longmapsto \dim(P\cap Q)$
is upper semicontinuous on $Y\times Y$. Hence, if $Y$ is irreducible
and positive-dimensional, there is an integer $j(Y)<k$ such that two
general distinct members of $Y$ intersect in a $j(Y)$-plane. Whenever
convenient, and in order to avoid trivialities, we will take
$j=j(Y)$.
\end{remark}

There are several notions of maximality for such families, and it will
be important to distinguish them.

\begin{definition}\label{def-maximalities}
Let $Y\subset \bG(k,n)$ be a family intersecting in $j$-planes.
\begin{enumerate}
    \item The family $Y$ is \defi{maximal} if it is irreducible and is
    not properly contained in any other irreducible family intersecting
    in $j$-planes.

    \item The family $Y$ is \defi{non-extendable} if every $k$-plane
    $\Lambda\subset \PP^n$ satisfying
    \[
    \dim(\Lambda\cap W)\geq j
    \qquad\text{for every }W\in Y
    \]
    is itself a member of $Y$. Otherwise, we say that $Y$ is
    \defi{extendable}.

    \item The family $Y$ is \defi{absolutely maximal} if it is maximal
    and non-extendable.
\end{enumerate}
\end{definition}

In \S\ref{sec-examples}, we will see examples of non-extendable
families that are not maximal and maximal families that are extendable
(see, for example, Examples \ref{ex-ogrady}, \ref{ex-maxsymp}, and
\ref{ex-maxnotabsmax}). We emphasize this point because these notions
of maximality are sometimes conflated in the literature. Given a
family, it is often difficult to prove that it is maximal or absolutely
maximal. In \S\ref{sec-examples}, we will prove the maximality of a
large number of families that we construct.

\begin{remark}\label{rem-maximal-projective}
When studying maximal families, there is no loss of generality in
restricting to projective families. Indeed, if $Y$ is irreducible,
then its closure $\overline Y$ in $\bG(k,n)$ is irreducible. Since
the condition $\dim(P\cap Q)\geq j$
is closed, the closure $\overline Y$ is again a family intersecting in
$j$-planes. If $Y$ is maximal, then $Y=\overline Y$. Hence, every
maximal family is projective.
\end{remark}

\begin{definition}\label{def-transversal}
Let $Y\subset \bG(k,n)$ be any subset. For integers $j\leq r<n$,
define the \defi{$r$-dimensional $j$-transversal locus} of $Y$ by
\[
\mathcal T_r^j(Y)
=
\left\{
\Omega\in\bG(r,n)
\ \middle|\
\dim(\Omega\cap W)\geq j
\text{ for every }W\in Y
\right\}.
\]
When $r=k$, we simply write
\[
\mathcal T_j(Y):=\mathcal T_k^j(Y).
\]
For $a\geq0$, define the iterates by
\[
\mathcal T_j^{(0)}(Y)=Y,
\qquad
\mathcal T_j^{(a+1)}(Y)
=
\mathcal T_j\bigl(\mathcal T_j^{(a)}(Y)\bigr).
\]
\end{definition}

We have the following basic lemma.

\begin{lemma}\label{lem-transversals}
Let $Y\subset \bG(k,n)$ be any subset.
\begin{enumerate}
    \item The locus $\mathcal T_r^j(Y)\subset \bG(r,n)$ is closed.
 \item If $Y_1\subseteq Y_2$, then $\mathcal T_j(Y_2)\subseteq \mathcal T_j(Y_1)$.
  \item For every $Y$, $Y\subseteq \mathcal T_j^{(2)}(Y)$
    and $\mathcal T_j^{(3)}(Y)=\mathcal T_j(Y)$.
    In particular, $\mathcal T_j^{(a+2)}(Y)=\mathcal T_j^{(a)}(Y)$ for $a \geq 1$.
    \item The family $Y$ is $j$-intersecting if and only if $Y\subseteq \mathcal T_j(Y)$. If $Y$ is $j$-intersecting, then
    $Y\subseteq \mathcal T_j^{(2)}(Y)
    \subseteq \mathcal T_j(Y)$, and $\mathcal T_j^{(2)}(Y)$ is  $j$-intersecting.
 \item If $Y$ is $j$-intersecting, then $Y$ is non-extendable if
    and only if $Y=\mathcal T_j(Y)$.
\end{enumerate}
\end{lemma}

\begin{proof}
For a fixed $W\in Y$, the condition $\dim(\Omega\cap W)\geq j$
defines a Schubert variety in $\bG(r,n)$. Since
$\mathcal T_r^j(Y)$ is the intersection of these Schubert varieties
as $W$ varies over $Y$, it is closed. This proves (1). Statement (2) is immediate from the definition.

To prove the first assertion in (3), let $W\in Y$. Every member of
$\mathcal T_j(Y)$ meets $W$ in dimension at least $j$, by the
symmetry of the incidence condition. Thus $W\in \mathcal T_j^{(2)}(Y)$.
Hence, $Y\subseteq \mathcal T_j^{(2)}(Y)$.
Applying the order-reversing property in (2) gives
$\mathcal T_j^{(3)}(Y)\subseteq \mathcal T_j(Y)$.
On the other hand, applying the inclusion
$A\subseteq \mathcal T_j^{(2)}(A)$ to
$A=\mathcal T_j(Y)$ gives $\mathcal T_j(Y)\subseteq \mathcal T_j^{(3)}(Y)$.
Therefore, $\mathcal T_j^{(3)}(Y)=\mathcal T_j(Y)$. Repeatedly applying $\mathcal T_j$ gives $\mathcal T_j^{(a+2)} (Y) = \mathcal T_j^{(a)}(Y)$ for $a \geq 1$.

Statement (4) follows from the definition of
$j$-intersecting. If $Y$ is $j$-intersecting, then
$Y\subseteq\mathcal T_j(Y)$. Applying the order-reversing property 
$\mathcal T_j^{(2)}(Y)\subseteq\mathcal T_j(Y)$.
Together with (3), this yields $Y\subseteq\mathcal T_j^{(2)}(Y)\subseteq\mathcal T_j(Y)$. Finally, if $W_1,W_2\in\mathcal T_j^{(2)}(Y)$, then
$W_1\in\mathcal T_j(Y)$, while $W_2$ meets every member of
$\mathcal T_j(Y)$ in dimension at least $j$. Hence
$\dim(W_1\cap W_2)\geq j$, so $\mathcal T_j^{(2)}(Y)$ is $j$-intersecting. Finally, statement (5) is immediate from  the definition of non-extendability.
\end{proof}

The following lemma provides the connection between non-extendable and
absolutely maximal families.

\begin{lemma}\label{lem-irrednonextend}
An irreducible, non-extendable family of $k$-planes intersecting in
$j$-planes is absolutely maximal.
\end{lemma}

\begin{proof}
Let $Y\subset Z\subset \bG(k,n)$ be irreducible families of $k$-planes
intersecting in $j$-planes. Since $Z$ is $j$-intersecting, every member
of $Z$ meets every member of $Y$ in dimension at least $j$. Hence,
$Z\subseteq\mathcal T_j(Y)$. If $Y$ is non-extendable, then
$\mathcal T_j(Y)=Y$, so $Z=Y$. Thus $Y$ is maximal. Since it is non-extendable by
assumption, it is absolutely maximal.
\end{proof}

\begin{corollary}\label{cor-absmax-transversal}
Let $Y\subset\bG(k,n)$ be an irreducible $j$-intersecting family.
Then $Y$ is absolutely maximal if and only if $\mathcal T_j(Y)=Y$.
\end{corollary}

\begin{remark}
A family $Y$ may be maximal and extendable; see
Example \ref{ex-maxnotabsmax}. The point is that
$\mathcal T_j(Y)$ need not itself be $j$-intersecting. Thus the
existence of additional $k$-planes meeting every member of $Y$ does
not necessarily produce a larger irreducible $j$-intersecting family
containing $Y$. For instance, $Y$ may be an irreducible
component of $\mathcal T_j(Y)$.
\end{remark}

\begin{lemma}\label{lem-projective}
A maximal family $Y\subset\bG(k,n)$ intersecting in $j$-planes is
positive-dimensional.
\end{lemma}

\begin{proof}
Suppose that $Y$ is zero-dimensional. Since $Y$ is irreducible, it
consists of a single $k$-plane $P$. Choose a $j$-plane
$\Lambda\subset P$. Then
\[
\left\{
W\in\bG(k,n)\mid \Lambda\subset W
\right\}
\]
is an irreducible positive-dimensional family of $k$-planes
intersecting in $j$-planes and properly containing $P$. Thus $Y$ is
not maximal, contrary to our assumption.
\end{proof}

\begin{remark}
There are zero-dimensional non-extendable families; see
Examples \ref{ex-ogrady} and \ref{ex-maxsymp}.
\end{remark}

The notion of maximality may depend on the ambient linear space. The
following proposition gives a precise criterion for when absolute
maximality persists after linearly embedding the ambient space in a larger projective space. 

\begin{proposition}\label{prop-ambient-stability}
Let $Y\subset\bG(k,n)$ be an absolutely maximal family of $k$-planes
intersecting in $j$-planes. Then exactly one of the following holds:
\begin{enumerate}
    \item $\mathcal T_{k-1}^j(Y)=\varnothing$. In this case $Y$
    remains absolutely maximal when regarded as a family in
    $\bG(k,m)$ for every $m\geq n$.

    \item $\mathcal T_{k-1}^j(Y)\neq\varnothing$. In this case $Y$ is
    extendable when regarded as a family in $\bG(k,m)$ for every
    $m>n$.
\end{enumerate}
\end{proposition}

\begin{proof}
Suppose first that $\Lambda\in\mathcal T_{k-1}^j(Y)$. Let $m>n$ and choose $p\in\PP^m\setminus\PP^n$.
Then the span $\Omega=\langle \Lambda,p\rangle$ 
is a $k$-plane not contained in $\PP^n$, hence not a member of $Y$.
For every $W\in Y$, $\dim(\Omega\cap W)
\geq
\dim(\Lambda\cap W)
\geq j$. Thus $\Omega$ extends $Y$, and $Y$ is extendable in every larger ambient projective space.

Conversely, suppose that $Y$ is extendable in $\PP^m$ for some
$m>n$. Then there is a $k$-plane $\Omega\subset\PP^m$ with 
$\Omega\notin Y$,
such that $\dim(\Omega\cap W)\geq j$  for every $W\in Y$.
Since $Y$ is non-extendable in the original $\PP^n$, the plane
$\Omega$ cannot be contained in $\PP^n$. Set
$\Lambda =\Omega\cap\PP^n$. Because every $W\in Y$ is contained in $\PP^n$, we have $\Omega\cap W=\Lambda \cap W$, and therefore
$\dim(\Lambda \cap W)\geq j$ for every $W\in Y$. Moreover,
$\dim \Lambda \leq k-1$. Choose a $(k-1)$-plane
$\Lambda'\subset\PP^n$ containing $\Lambda$.  Then
$\dim(\Lambda'\cap W)\geq j$  for every $W\in Y$,
so $\Lambda'\in\mathcal T_{k-1}^j(Y)$. Therefore,
$\mathcal T_{k-1}^j(Y)=\varnothing$
if and only if $Y$ remains non-extendable in every larger ambient
projective space. Since $Y$ remains irreducible, Lemma
\ref{lem-irrednonextend} implies absolute maximality in the first case.
\end{proof}

\subsection{Duality}\label{subsec-duality}

Let $V$ be an $(n+1)$-dimensional vector space and assume that
$n>2k-j$. There is a natural isomorphism
\[
\operatorname{Gr}(k+1,V)
\longrightarrow
\operatorname{Gr}(n-k,V^*),
\qquad
U\longmapsto U^\perp.
\]
Projectively, this gives a natural isomorphism
$\bG(k,\PP(V))
\longrightarrow
\bG(n-k-1,\PP(V^*))$.
After choosing an isomorphism $V\simeq V^*$, we may non-canonically
identify this with an isomorphism
$\bG(k,n)\simeq\bG(n-k-1,n)$.
For a family $Y\subset\bG(k,n)$, let $Y^*$ denote its image under this
duality.

If $Y$ is a family of $k$-planes intersecting in $j$-planes, then
$Y^*$ is a family of $(n-k-1)$-planes intersecting in
\[
j^*:=n-2k+j-1
\]
planes. This duality is especially useful when $n=2k+1$, since in that
case $Y$ and $Y^*$ are both families of $k$-planes intersecting in
$j$-planes in $\bG(k,n)$.

\begin{lemma}\label{lem-duality}
Assume that $n>2k-j$. Let $Y$ be a maximal, respectively absolutely
maximal, family of $k$-planes intersecting in $j$-planes in
$\bG(k,n)$. Then $Y^*$ is a maximal, respectively absolutely maximal,
family of $(n-k-1)$-planes intersecting in $(n-2k+j-1)$-planes.
\end{lemma}

\begin{proof}
Let $W_1,W_2\in Y$. Since $\dim(W_1\cap W_2)\geq j$,
we have
\[
\dim\langle W_1,W_2\rangle
=
2k-\dim(W_1\cap W_2)
\leq 2k-j.
\]
Therefore,
\[
\dim(W_1^\perp\cap W_2^\perp)
=
n-\dim\langle W_1,W_2\rangle-1
\geq n-2k+j-1.
\]
Thus $Y^*$ is a family intersecting in $(n-2k+j-1)$-planes.

We first prove the assertion about maximality. Suppose
$Y^*\subseteq Z$
for an irreducible family $Z$ of $(n-k-1)$-planes intersecting in
$(n-2k+j-1)$-planes. Applying duality gives
$Y\subseteq Z^*$.
Since duality preserves irreducibility and $Z^*$ is a family of
$k$-planes intersecting in $j$-planes, maximality of $Y$ implies
$Z^*=Y$. Applying duality once more gives $Z=Y^*$. Hence $Y^*$ is maximal.

Now suppose that $Y$ is non-extendable. Let $U$ be an
$(n-k-1)$-plane satisfying
$$\dim(U\cap W^*)\geq n-2k+j-1 \quad 
\mbox{for every} \  W\in Y.$$
Dualizing the incidence inequality shows that
\[
\dim(U^\perp\cap W)\geq j
\qquad\text{for every }W\in Y.
\]
Since $Y$ is non-extendable,
$U^\perp\in Y$. Hence $U\in Y^*$, so $Y^*$ is non-extendable. Since duality is an involution, the
converse implication also holds. By Lemma \ref{lem-irrednonextend}, absolute maximality is
preserved by duality.
\end{proof}

\begin{remark}\label{rem-duality-selfdual}
In the self-dual range $n=2k+1$, the duality preserves the parameters
$k$ and $j$. In particular, it defines an involution on the set of
maximal, respectively absolutely maximal, $j$-intersecting families in
$\bG(k,2k+1)$.
\end{remark}

\section{Examples}\label{sec-examples}
In this section, we introduce a set of examples of families of $k$-planes intersecting in $j$-planes.

\subsection{Schubert families}

Certain Schubert varieties provide the basic examples of absolutely maximal families. We will regard these families as the trivial families and look for other examples. In this subsection, assume
$0\le j<k$ and  $n>2k-j$.

\begin{example}[Schubert families]\label{ex-schubert}
For $0\le i\le k-j$ and a fixed linear space
$\Lambda\cong\PP^{j+2i}$, define
\[
S_i(j,k,n)(\Lambda)=
\{W\in\bG(k,n):\dim(W\cap\Lambda)\ge i+j\}.
\]
When no confusion is possible we write $S_i$.
For $k=2$, $j=0$, and $n\ge5$, these are the families of planes
\begin{enumerate}
\item through a fixed point;
\item meeting a fixed plane in a line;
\item contained in a fixed $\PP^4$.
\end{enumerate}
\end{example}

\begin{remark}\label{rem-schubert-duality}
Set $j^*=n-2k+j-1$ and $k^*=n-k-1$. The projective duality discussed in \S \ref{subsec-duality} gives
\[
S_i(j,k,n)(\Lambda)^*
=S_{k-j-i}(j^*,k^*,n)(\Lambda^\perp).
\]
Indeed, if $W$ is a $k$-plane and $s=\dim(W\cap\Lambda)$, then
\[
\dim(W^\perp\cap\Lambda^\perp)=n-k-j-2i+s-1.
\]
In particular, when
$n=2k+1$, duality sends the index $i$ to $k-j-i$.
\end{remark}

\begin{proposition}\label{prop-schubert}
The family $S_i(j,k,n)(\Lambda)$ is absolutely maximal and
\[
\dim S_i=i(j+i+1)+(k-j-i)(n-k).
\]
More generally, for $j\le r<n$,
\[
\mathcal T_r^j(S_i)=
\begin{cases}
\{\Omega\in\bG(r,n):\dim(\Omega\cap\Lambda)\ge i+j\},
  &r<n-k+j,\\[2pt]
\bG(r,n),&r\ge n-k+j.
\end{cases}
\]
\end{proposition}
\begin{proof}
Two members of $S_i$ meet $\Lambda$ in dimension at least $i+j$.
Since $\dim\Lambda=j+2i$, their intersections with $\Lambda$ meet in
dimension at least $j$. Thus $S_i$ is $j$-intersecting.

Consider the incidence variety of pairs $(T,W)$ with
$T\subset\Lambda\cap W$ and $\dim T=i+j$, $\dim W=k$.
It is a Grassmann bundle over $\bG(i+j,j+2i)$, hence irreducible, and its
image is $S_i$. A general member $W$ meets $\Lambda$ in exactly dimension
$i+j$, since the inequality $n>2k-j$ implies $n>k+i$. The incidence map
is therefore generically one-to-one. Its dimension is
\[
(i+j+1)i+(k-i-j)(n-k),
\]
which proves the dimension formula.

Fix an $r$-plane $\Omega$ and set $s=\dim(\Omega\cap\Lambda)$.
A general $(i+j)$-plane $T\subset\Lambda$ meets $\Omega$ in dimension
$b=\max\{-1,s-i\}$. A general $k$-plane $W\supset T$ then satisfies
\[
\dim(W\cap\Omega)=\max\{b,k+r-n\}.
\]
The latter equality follows by choosing the extension of $T$ in general
position in the quotient by $\Lambda$. Conversely, every
$W\in S_i$ contains such a $T$, and we have 
\begin{equation}\label{eq-schubert-transversal-minimum}
\min_{W\in S_i}\dim(W\cap\Omega)
=\max\{-1,s-i,k+r-n\}.
\end{equation}
This proves the formula for $\mathcal T_r^j(S_i)$.
Taking $r=k$ and using $2k-n<j$ gives
$\mathcal T_j(S_i)=S_i$. Irreducibility and
Lemma~\ref{lem-irrednonextend} imply that $S_i$ is absolutely maximal.
\end{proof}

\begin{corollary}\label{cor-schubert-ambient}
Among the Schubert families exactly $S_{k-j}$, the family of $k$-planes contained in a fixed $\PP^{2k-j}$,  remains absolutely
maximal in every larger ambient projective space. 
\end{corollary}
\begin{proof}
Proposition~\ref{prop-schubert} gives $\mathcal T_{k-1}^j(S_i)=\varnothing
\quad\Longleftrightarrow\quad i=k-j$.
The assertion for $i=k-j$ follows from Corollary~\ref{cor-absmax-transversal}. For $i<k-j$, the same incidence condition defining the Schubert variety in $\PP^n$ defines a strictly larger Schubert variety in $\PP^m$ for $m>n$.
\end{proof}

\subsection{Families intersecting in hyperplanes}

\begin{proposition}\label{prop-intersectk1}
Let $k>0$ and $n>k+1$. Every nonempty set of $k$-planes in $\PP^n$ whose
members pairwise intersect in dimension at least $k-1$ is contained in
one of the following families:
\begin{enumerate}
\item the $k$-planes through a fixed $(k-1)$-plane;
\item the $k$-planes contained in a fixed $(k+1)$-plane.
\end{enumerate}
Consequently, these are the only maximal families, and also the only
non-extendable families, with this incidence condition. Both are absolutely
maximal.
\end{proposition}
\begin{proof}
We may assume that the family parameterizes more than one $k$-plane. Choose distinct members $W_1,W_2$ of the family, and set
\[
I=W_1\cap W_2,\qquad S=\langle W_1,W_2\rangle.
\]
Then $\dim I=k-1$ and $\dim S=k+1$. For any other member $W$, the
hyperplanes $W\cap W_1$ and $W\cap W_2$ either coincide, in which case
$I\subset W$, or span $W$, in which case $W\subset S$. The two resulting families are $S_0(k-1,k,n)$ and $S_1(k-1,k,n)$, so
Proposition~\ref{prop-schubert} implies the remaining assertions.
\end{proof}

\begin{corollary}\label{cor-linear-Gr2}
Let $\dim V\ge3$. If a vector subspace $A\subset\bigwedge^2V$ consists
entirely of decomposable bivectors and zero, then either
\[
A\subset v\wedge V\quad\text{for some }0\ne v\in V,
\qquad\text{or}\qquad
A\subset\bigwedge^2H\quad\text{for some }\dim H=3.
\]
\end{corollary}
\begin{proof}
Any two nonproportional bivectors in $A$ span a line $\ell$ on the Pl\"ucker embedding of $\bG(1, \PP(V))$ since by assumption every element in $A$ is decomposable. The lines in $\PP(V)$ corresponding to the bivectors in $\ell$, therefore, intersect.
Proposition~\ref{prop-intersectk1}, then implies that they either contain a common
point $v$ so that $A \subset v \wedge V$ or are contained in a fixed plane $\PP(H)$ with $\dim(H) =3$ so that $A \subset \bigwedge^2 H$. 
\end{proof}

Now we give a sequence of more interesting families of $k$-planes intersecting in $j$-planes. 

\subsection{Spans of intersecting subvarieties} 

\begin{construction}\label{cons-intersecting-subvarieties}
Let $X\subset\PP^N$ be a smooth projective variety of dimension $d$, and
let $\alpha \in H^*(X)$ be the cohomology class of an $\ell$-dimensional subvariety,
where $2\ell\ge d$. Assume $\alpha^2\ne0$. Two subvarieties representing
$\alpha$ cannot be disjoint since their cohomology classes have nonzero product.
Every component of a nonempty intersection has dimension at least
$2\ell-d$.

Let $\mathcal H$ be an irreducible component of a Hilbert scheme of $X$
whose members have class $\alpha$. On a dense open subset, suppose the
linear span of a member has dimension $k$. Map that open subset to
$\bG(k,N)$ by taking spans, and let $Y$ be the closure of the image.
If the span of the intersection of two general members of $\mathcal H$
has dimension $j$, then $Y$ is $j$-intersecting. Indeed,
\[
\langle Z_1\cap Z_2\rangle
\subseteq\langle Z_1\rangle\cap\langle Z_2\rangle,
\]
and the incidence condition is closed. We do not require the equality of these two linear spaces. An especially important case is when $d=2\ell$ and 
$\alpha^2>0$.
\end{construction}

\begin{example}
The family of $k$-planes in a fixed $\PP^{2k}$ is obtained by taking
$X=\PP^{2k}$ and $\alpha$ to be the class of a $k$-plane.
\end{example}

The following observation is useful for proving non-extendability in
homogeneous examples.

\begin{lemma}\label{lem-homogeneous-transversals}
Let $X\subset\PP^N$ be a smooth projective variety of dimension $2a$
with a transitive action of a connected algebraic group, and let $Y$ be
an orbit of projective $a$-planes contained in $X$. Every $a$-plane
meeting every member of $Y$ is contained in $X$. No linear space of
dimension less than $a$ meets every member of $Y$.
\end{lemma}
\begin{proof}
If an $a$-plane $\Lambda$ is not contained in $X$, then
$\dim(\Lambda\cap X)\le a-1$. By Kleiman's transversality theorem
\cite{kleiman}, a general translate of a member of $Y$ is disjoint from
$\Lambda\cap X$, hence from $\Lambda$. The same argument applies to any
linear space of dimension less than $a$.
\end{proof}

\begin{example}[Half-dimensional linear spaces in quadrics]
\label{ex-linearspinquadric}
Let $\ell\ge1$, and let $Q\subset\PP^{4\ell+1}$ be a smooth quadric of
dimension $4\ell$. Its $2\ell$-planes have two connected components.
Two members of the same component intersect, while general members of
opposite components are disjoint. These are the usual parity properties
of maximal isotropic subspaces; see \cite[\S2]{coskun:og}.
\end{example}

\begin{proposition}\label{prop-quadricam}
Let $Y$ be either component of the family of $2\ell$-planes on $Q^{4\ell}$. Then $T_j(Y)=Y$ and $Y$  is an
absolutely maximal intersecting family. Furthermore, $T_r^0(Y) = \varnothing$ for $r < k$ and $Y$ remains absolutely maximal in every
larger ambient projective space.
\end{proposition}
\begin{proof}
The special orthogonal group acts transitively on each component, and each
component is irreducible. By Lemma~\ref{lem-homogeneous-transversals}, a
$2\ell$-plane meeting every member lies on $Q$. A member of the opposite
component is disjoint from a general member of the chosen component.
Thus $T_j(Y)=Y$ and $T_r^0(Y)=\varnothing$ for $r<k$. Lemma \ref{lem-irrednonextend} and Proposition \ref{prop-ambient-stability} imply the proposition.
\end{proof}

\begin{remark}
In Proposition \ref{prop-quadricam}, the parity assumption is essential. On a smooth quadric of dimension
$2\ell$ with $\ell$ odd, two general $\ell$-planes in the same component are
disjoint. For $\ell=2$, Proposition~\ref{prop-quadricam} gives a three-dimensional family of intersecting planes on a quadric fourfold in $\PP^5$.
\end{remark}

\begin{example}[Linear spaces in the Grassmannian of lines]
\label{ex-linspacesG(1,n)}
Let $n\ge2$, let $\dim V=n+1$, and consider
$\Gr(2,V)=\bG(1,n)\subset\PP(\bigwedge^2V)$. The lines through a fixed
point $[v]\in\PP(V)$ form the linear space $\PP(v\wedge V)\cong\PP^{n-1}$. This is the Schubert variety of class $\sigma_{n-1}$. The resulting family
is parametrized by $\PP(V)$, and for independent $v,w$,
$(v\wedge V)\cap(w\wedge V)=\CC(v\wedge w)$.
\end{example}

\begin{proposition}\label{prop-grassmannian-stars}
The family $Y$ in Example~\ref{ex-linspacesG(1,n)} is absolutely maximal and remains
absolutely maximal in every larger ambient projective space.
\end{proposition}
\begin{proof}
The case $n=2$ is trivial and the case $n=3$ is covered by Proposition \ref{prop-quadricam}. Hence, we assume that $n \geq 4$.
The Grassmannian has dimension $2(n-1)$. By
Lemma~\ref{lem-homogeneous-transversals}, any $(n-1)$-plane meeting the
whole family lies in the Grassmannian. By Corollary~\ref{cor-linear-Gr2},
its vector space is contained in $v\wedge V$ or in $\bigwedge^2H$ for
some three-dimensional $H$. For $n\ge4$, the latter space has dimension only $2$, which is less than $n-1$. By 
Lemma~\ref{lem-homogeneous-transversals}, $T_r^0(Y) = \varnothing$ if $r < n-1$ and the proposition  follows
from Proposition~\ref{prop-ambient-stability}.
\end{proof}

\begin{example}[Half-dimensional self-dual Schubert varieties]
\label{ex-selfdualschubert}
Let $X$ be a rational homogeneous variety of even dimension with a fixed
equivariant projective embedding, and let $\sigma$ be a middle-dimensional
Schubert class satisfying $\sigma^2=[\mathrm{pt}]$. Translates of the
corresponding Schubert variety have spans of the same dimension, and
the closure of the family of their spans forms an intersecting family. 

This family need not be maximal. For example, there can be deformations of the Schubert varieties that are not themselves Schubert varieties (see \cite{coskun:rigid}).
\end{example}

\begin{example}
\label{ex-nonrigid-sigma21} Consider Schubert varieties with class $\sigma_{2,1}$ in $\bG(1, 4)$. These Schubert varieties parameterize lines that are contained in a hyperplane $H$ and meet a fixed line $\ell \subset H$. Hence, the parameter space of such Schubert varieties has dimension $8$. We can enlarge this family to the family of lines that lie in a hyperplane section of $\bG(1, H)$ for a hyperplane $H$. This family has dimension 9 and their spans are still intersecting linear spaces since the class of these varieties are still $\sigma_{2,1}$. 
\end{example}

\subsection{Veronese and Segre--Veronese families}

\begin{construction}\label{cons-veronese}
Let $Y\subset\bG(k,n)$ be a family of $k$-planes intersecting in $j$-planes, and let $d\geq1$. Write $\PP^n=\PP(V)$. Replacing each member $\PP(U)$ of $Y$ by
\[
   \langle\nu_d(\PP(U))\rangle=\PP(\Sym^dU)
   \subset\PP(\Sym^dV)
\]
gives a family of $\bigl(\binom{k+d}{d}-1\bigr)$-planes intersecting in $\bigl(\binom{j+d}{d}-1\bigr)$-planes.
\end{construction}

This construction does not in general preserve maximality. For example, the planes spanned by conics through a fixed point $p\in\nu_2(\PP^n)$ form an $(n-1)$-dimensional family which is properly contained in the $2\left(\binom{n+2}{2}-3\right)$-dimensional family of all planes through that point in $\PP^{\binom{n+2}{2}-1}$.

We will use the following criterion to prove maximality for certain homogeneous families.

\begin{lemma}\label{lem-borel-local-rigidity}
Let a connected linear algebraic group $G$ act on a reduced projective variety $Z$, and let $B\subset G$ be a Borel subgroup. Suppose that $Z$ contains a smooth closed $G$-orbit $Y$, that $Z$ has a unique $B$-fixed point $y$, and that $y\in Y$. If $\dim T_yZ=\dim Y$,
then $Z=Y$.
\end{lemma}

\begin{proof}
Since $Y\subset Z$, the local dimension of $Z$ at $y$ is at least $\dim Y$. The assumption $\dim T_yZ=\dim Y$ therefore implies that $Z$ is smooth at $y$. In particular, only one irreducible component of $Z$ passes through $y$.

The connected group $B$ preserves each irreducible component of $Z$. By the Borel fixed point theorem \cite[Theorem 10.4]{borel}, each such component contains a $B$-fixed point, necessarily $y$ since by assumption the $B$-fixed point is unique. Hence $Z$ has only one irreducible component and since the closed subvariety $Y$ has the same dimension as $Z$, we conclude that  $Z=Y$.
\end{proof}

\begin{example}[Half-dimensional subvarieties in Veronese varieties]\label{ex-halfveronese}
Let $k\geq1$ and $d\geq1$, and let $V$ have dimension $2k+1$. The family
\[
   Y_{k,d}
   =\left\{\PP(\Sym^dU)\ \middle|\ U\in\operatorname{Gr}(k+1,V)\right\}
   \subset
   \bG\left(\binom{k+d}{d}-1,\binom{2k+d}{d}-1\right)
\]
consists of the spans of the Veronese images of the $k$-planes in $\PP^{2k}$.
It is an intersecting family, and two general members intersect in a point.
\end{example}

\begin{proposition}\label{prop-veroneseintersect}
Let $k\geq1$ and $d\geq1$, and set
\[
   R=\binom{k+d}{d},\qquad
   E=\Sym^dV,\qquad \dim V=2k+1.
\]
Every projective linear subspace of $\PP(E)$ that meets every member of $Y_{k,d}$ has dimension at least $R-1$. The common transversals of dimension $R-1$ are precisely the members of $Y_{k,d}$.

Consequently, $Y_{k,d}$ is an absolutely maximal family of intersecting $(R-1)$-planes. It remains absolutely maximal after any linear embedding of $\PP(E)$ into a larger projective space.
\end{proposition}

\begin{proof}
For $1\leq a\leq\dim E$, let
\[
   I_a=
   \left\{A\in\operatorname{Gr}(a,E)\ \middle|\
      A\cap\Sym^dW\neq0
      \text{ for every }W\in\operatorname{Gr}(k+1,V)
   \right\},
\]
with its reduced induced structure. Each $I_a$ is a closed projective locus preserved by $G=\operatorname{PGL}(V)$.

\smallskip
We check the hypotheses of Lemma \ref{lem-borel-local-rigidity}.
Choose a basis $x_0,\ldots,x_{2k}$ of $V$ and a Borel subgroup whose elements send $x_i$ into $\langle x_i,\ldots,x_{2k}\rangle$. Put
\[
   U_-=\langle x_0,\ldots,x_k\rangle,
   \qquad
   U_+=\langle x_k,\ldots,x_{2k}\rangle.
\]
Assume that $I_a\neq\varnothing$. By the Borel fixed point theorem, $I_a$ contains a $B$-fixed subspace $A$. The diagonal torus has distinct one-dimensional monomial weight spaces in $E$, so $A$ is spanned by monomials. Since
$A\cap\Sym^dU_-\neq0$, it contains a monomial in $x_0,\ldots,x_k$.
Applying the substitutions $x_i\mapsto x_i+t_ix_k$ for $i<k$ and taking coefficients shows that $x_k^d\in A$.
The substitutions
\[
   x_k\longmapsto x_k+\sum_{h>k}t_hx_h
\]
then show that $\Sym^dU_+\subset A$.
It follows that $a\geq R$, with equality exactly when
$A=A_0:=\Sym^dU_+$.
In particular, $I_R$ has a unique $B$-fixed point.

The assignment $U\mapsto\Sym^dU$ identifies $\operatorname{Gr}(k+1,V)$ with a smooth closed $G$-orbit $Y\subset\operatorname{Gr}(R,E)$ of dimension $k(k+1)$. Now we compute the tangent space at the Borel fixed point.
Let $A=\Sym^dU$, where $\dim U=k+1$, and choose a complement $Q$ with $V=U\oplus Q$.
The tangent space of the ambient Grassmannian is
\[
   T_A\operatorname{Gr}(R,E)=\operatorname{Hom}(A,E/A).
\]
Fix $0\neq u\in U$, and consider a $(k+1)$-dimensional subspace $W$ with $W\cap U=\mathbb Cu$.
Then
$\Sym^dW\cap A=\mathbb Cu^d$.
By considering, the tangent space to the Schubert variety of $R$-planes intersecting  $\Sym^dW$, we conclude that every $\phi\in T_AI_R$ satisfies
\begin{equation}\label{eq-veronese-tangent-incidence}
   \phi(u^d)\in(A+\Sym^dW)/A.
\end{equation}

We claim that
\begin{equation}\label{eq-veronese-shear-intersection}
   \bigcap_{\substack{\dim W=k+1\\W\cap U=\mathbb Cu}}
       (A+\Sym^dW)/A
   =u^{d-1}Q.
\end{equation}
Choose $U=\mathbb Cu\oplus U_1$. Every $W$ occurring in the intersection has the form
\[
   W_g=\mathbb Cu\oplus\{q+g(q):q\in Q\},
   \qquad g\in\operatorname{Hom}(Q,U_1).
\]
Write $M_g=(A+\Sym^dW_g)/A$. At $g=0$,
\[
   M_0=\bigoplus_{j=1}^d u^{d-j}\Sym^jQ.
\]
Let
$F=\sum_{j=1}^d u^{d-j}F_j\in\bigcap_gM_g$,
where $F_j\in\Sym^jQ$.
The intersection $\bigcap_gM_g$ is preserved by the shears fixing $U$ and sending a basis vector $q_i$ of $Q$ to $q_i+tb$, for $b\in U_1$.
It is therefore preserved by their infinitesimal operators
$b\,\partial/\partial q_i$.
For a nonzero $b\in U_1$, the term
\[
   u^{d-j}b\,\frac{\partial F_j}{\partial q_i},
   \qquad j\geq2,
\]
has positive $Q$-degree and a factor from $U_1$, so it cannot belong to $M_0$. Comparing the $Q$-degrees shows that
$\partial F_j/\partial q_i=0$ for every $i$ and every $j\geq2$.
Over $\mathbb C$, this forces $F_j=0$ for $j\geq2$.
Conversely,
\[
   u^{d-1}q
   \equiv u^{d-1}(q+g(q))\pmod A
\]
for every $g$, proving \eqref{eq-veronese-shear-intersection}.

Combining \eqref{eq-veronese-tangent-incidence} and
\eqref{eq-veronese-shear-intersection}, we obtain
\[
   \phi(u^d)\in u^{d-1}Q
   \qquad\text{for every }u\in U.
\]
Since pure powers span $\Sym^dU$, the image of $\phi$ lies in the summand
$\Sym^{d-1}U\otimes Q\subset E/A$.
On $\PP(U)$, its values on pure powers define a bundle map that factors as
\[
   \mathcal O_{\PP(U)}(-d)
   \longrightarrow
   \mathcal O_{\PP(U)}(1-d)\otimes Q
   \subset
   \bigl(\Sym^{d-1}U\otimes Q\bigr)\otimes
   \mathcal O_{\PP(U)}.
\]
Such maps are parametrized by
\[
   Q\otimes H^0\bigl(\PP(U),\mathcal O_{\PP(U)}(1)\bigr)
   =\operatorname{Hom}(U,Q).
\]
Thus $\phi(u^d)=u^{d-1}\theta(u)$ for a linear map
$\theta:U\to Q$.
Putting $\psi=\theta/d$, we conclude, again because pure powers span, that
\begin{equation}\label{eq-symmetric-power-differential}
   \phi(u_1\cdots u_d)
   =D_\psi(u_1\cdots u_d)
   :=\sum_{i=1}^d
      u_1\cdots u_{i-1}\psi(u_i)u_{i+1}\cdots u_d
      \pmod A.
\end{equation}
Conversely, every $D_\psi$ occurs as the derivative of the family
$\Sym^d(\operatorname{graph}(t\psi))$.
These derivatives are linearly independent as $\psi$ varies, since
$D_\psi(u^d)=d\,u^{d-1}\psi(u)$.
Hence
\[
   T_AI_R=T_AY,
   \qquad \dim T_AI_R=k(k+1).
\]
Applying Lemma \ref{lem-borel-local-rigidity} at $A_0$ gives $I_R=Y$.
This proves the asserted classification of minimum-dimensional common transversals.

\smallskip

The family $Y_{k,d}$ is irreducible, and the equality $I_R=Y$ says that it is non-extendable. It is therefore absolutely maximal.
Now suppose $E\subset E'$ and an $R$-dimensional subspace $A'\subset E'$ meets every $\Sym^dU$ nontrivially.
Then $A'\cap E$ is a common transversal inside $E$, so the dimension bound gives
$\dim(A'\cap E)\geq R$.
Thus $A'\subset E$, and the classification already proved implies
$A'=\Sym^dU$ for some $U$.
This proves absolute maximality in every larger ambient projective space by Proposition \ref{prop-ambient-stability}.
\end{proof}

For $k=1$ and $d=2$, Proposition \ref{prop-veroneseintersect} recovers the absolute maximality of the planes meeting a Veronese surface in a conic.

A very similar argument, which we omit, applies to products and yields the following

\begin{proposition}[Segre--Veronese families]\label{prop-segre-veronese-intersect}
Let $s\geq1$, and for $1\leq i\leq s$ let $k_i\geq1$, $d_i\geq1$, and $\dim V_i=2k_i+1$. Set
\[
   E_i=\Sym^{d_i}V_i,\qquad
   E=\bigotimes_{i=1}^sE_i,\qquad
   R=\prod_{i=1}^s\binom{k_i+d_i}{d_i}.
\]
The family
\[
   Y=
   \left\{
      \PP\left(\bigotimes_{i=1}^s\Sym^{d_i}U_i\right)
      \ \middle|\
      U_i\in\operatorname{Gr}(k_i+1,V_i)
   \right\}
\]
is an absolutely maximal family of intersecting $(R-1)$-planes in $\PP(E)$.
Its parameter space is
$\prod_i\operatorname{Gr}(k_i+1,V_i)$, of dimension
$\sum_i k_i(k_i+1)$, and two general members intersect in a point.

Every projective linear subspace meeting all members of $Y$ has dimension at least $R-1$, and equality holds precisely for the members of $Y$.
The family remains absolutely maximal in every larger ambient projective space.
\end{proposition}

\begin{example}\label{ex-segre-lines}
Consider the Segre embedding
$\PP^2\times\PP^2\subset\PP^8$.
For lines $L,M\subset\PP^2$, the quadric surface $L\times M$ spans a $\PP^3$.
These spans form a four-dimensional family parametrized by
$(\PP^2)^\vee\times(\PP^2)^\vee$.
Two general members intersect at the point corresponding to
$(L\cap L',M\cap M')$.
Taking $s=2$ and $k_1=k_2=d_1=d_2=1$ in
Proposition \ref{prop-segre-veronese-intersect} shows that this family is absolutely maximal, and remains so in every larger ambient projective space.
\end{example}

\subsection{Tangent linear spaces}\label{subsec-tangent-examples}

Projective tangent spaces provide further examples of intersecting families. 

\begin{construction}\label{cons-connecting-tangents}
Let $X\subset\PP^N$ be an irreducible variety of dimension $k$. Suppose that, for two general smooth points $x,y\in X$, there is an $m$-dimensional subvariety $Z\subset X$ containing $x$ and $y$ whose linear span has dimension at most $h$. Assume that
\[
0\leq j:=2m-h<k.
\]
Then the closure of the image of the Gauss map
\[
X_{\operatorname{sm}}\longrightarrow\bG(k,N),
\qquad x\longmapsto T_xX,
\]
is an irreducible family of $k$-planes intersecting in $j$-planes.
\end{construction}

\begin{proof}
The embedded projective tangent spaces $T_xZ$ and $T_yZ$ have dimension at least $m$ and lie in $\langle Z\rangle$. Consequently,
\[
\dim(T_xX\cap T_yX)
\geq\dim(T_xZ\cap T_yZ)
\geq 2m-h=j.
\]
Here $Z$ need not be smooth at $x$ or $y$.  Since $X$ is irreducible, the family is irreducible.  
\end{proof}

\begin{example}[Tangent spaces to a quadratic Veronese]\label{ex-tangentveronese}
Let $V$ be a vector space of dimension $n+1$. The tangent space to
\[
\nu_2(\PP(V))\subset\PP(\Sym^2V)
\]
at $[L^2]$ is $\PP(LV)$, where $LV\subset\Sym^2V$ is the space of quadratic forms divisible by $L$. For linearly independent $L_1,L_2\in V$,
\[
L_1V\cap L_2V=\langle L_1L_2\rangle.
\]
Thus distinct tangent spaces meet in a unique point. Geometrically, this is the point where the tangent lines at $[L_1^2]$ and $[L_2^2]$ to the conic passing through $[L_1^2]$ and $[L_2^2]$ meet.
\end{example}

\begin{proposition}\label{prop-tangent}
Let $n\geq2$. The projective tangent spaces to $\nu_2(\PP^n)$ form an absolutely maximal family of intersecting $n$-planes. This remains true after any linear embedding of the ambient projective space into a larger projective space.
\end{proposition}

\begin{proof}
Set $\PP^n = \PP(V)$ for an $(n+1)$-dimensional vector space and let $A \subset \Sym^2(V)$ be a linear space such that $A \cap LV \not= 0$ for every $[L]\in \PP(V)$. Consider the closed incidence correspondence
\[
I_A=\{([L],[q])\in\PP(V)\times\PP(A):q\in LV\}.
\]
The first projection is surjective by assumption. A nonzero quadratic form has at most two distinct linear factors up to scalar, so every nonempty fiber of the second projection is finite. Hence,
\[
n\leq\dim I_A
=\dim\operatorname{pr}_2(I_A)
\leq\dim\PP(A),
\]
which proves $\dim A\geq n+1$.

Suppose that equality holds. The image of the second projection is closed, since $I_A$ is projective, and has the same dimension as $\PP(A)$. It is therefore all of $\PP(A)$. Every nonzero member of $A$ is consequently a product of two linear forms.  Equivalently, its symmetric matrix has rank at most two.

The classification of symmetric matrix spaces of maximum dimension, applied with upper rank two, now gives the following possibilities over $\mathbb C$: either $A=L_0V$, or  $n=2$ and $A=\Sym^2W$
for a two-dimensional subspace $W\subset V$ (see \cite[Theorem 1.4]{dSP16}). In the second case, choose $L\notin W$. Then $LV\cap\Sym^2W=0$, contrary to the incidence hypothesis. Thus only $A=L_0V$ is possible. Conversely, $L_0V$ meets $LV$ in the nonzero vector $L_0L$ for every $L$. Moreover, the tangent spaces form a closed irreducible family, as they are the image of $\PP(V)$ under the algebraic map $[L]\mapsto LV$. The proposition now follows from Lemma \ref{lem-irrednonextend} and Proposition \ref{prop-ambient-stability}.
\end{proof}

\begin{example}[Tangent spaces to the Grassmannian of lines]\label{ex-tangentgrassmannian} If $n\geq 3$, then the family of tangent spaces to the Grassmannian $\bG(1,n)$ in its Pl\"ucker embedding gives an irreducible family of $2(n-1)$-planes intersecting in 3-planes in $\PP^{\binom{n+1}{2}-1}$. Indeed, if $\ell_1 = \PP(W_1)$ and $\ell_2 = \PP(W_2)$ are two skew lines in $\PP^n= \PP(V)$, then they span a $\PP^3$. Consequently, there is a quadric fourfold (namely, the image of $\bG(1,3)$ under the Pl\"ucker embedding) containing $[\ell_1], [\ell_2] \in \bG(1,n)$. The tangent space $T_{[\ell_i]} \bG(1,n) \cong W_i \wedge V$. Hence,
$T_{[\ell_1]}\bG(1,n) \cap T_{[\ell_2]}\bG(1,n) = \PP(W_1 \wedge W_2),$ hence is a $\PP^3$.  
\end{example}

\begin{lemma}\label{lem-grassmannian-transversals}
Let $\dim V=n+1\geq4$, and let $A\subset\bigwedge^2V$ be a vector subspace such that
\begin{equation}\label{eq-grassmannian-transversal}
\dim\bigl(A\cap(U\wedge V)\bigr)\geq4
\qquad\text{for every }U\in\operatorname{Gr}(2,V).
\end{equation}
Then $\dim A\geq2n-1$. If $n\geq 5$, equality holds if and only if
$A=U_0\wedge V$
for some two-dimensional subspace $U_0\subset V$.
\end{lemma}

\begin{proof}
Write $\dim V=n+1$ and assume $\dim A\leq2n-1$. Set
$K_U=A\cap(U\wedge V)$. Every bivector in $K_U$ has rank at most four.

We first show that $K_U$ contains rank-four bivectors for general $U$.
Otherwise, since $\dim K_U\geq4$, Corollary~\ref{cor-linear-Gr2}
gives $K_U\subset a(U)\wedge V$ for some $[a(U)]\in\PP(U)$.
The closed locus
\[
X=\{[x]\in\PP(V):\dim(A\cap(x\wedge V))\geq4\}
\]
therefore meets a general line, so $\dim X\geq n-1$.
Choose linearly independent vectors $x_1,\ldots,x_n$ representing
points of $X$ and extend them to a basis of $V$. Counting pivot
coordinates in an echelon basis of $A$, each of which belongs to at
most two coordinate stars, gives
\begin{equation}\label{eq-wedge-star-count}
4n\leq\sum_{i=1}^{n}\dim\bigl(A\cap(x_i\wedge V)\bigr)
\leq2\dim A\leq4n-2,
\end{equation}
a contradiction.

Consider the rank-four incidence
\[
I=\{(U,[\omega]):\omega\in K_U,\ \operatorname{rank}(\omega)=4\}
\subset\operatorname{Gr}(2,V)\times\PP(A).
\]
We have $\dim I\geq2n+1$. For fixed $[\omega]$, the admissible
$U$ are the Lagrangian two-planes in the four-dimensional support
of $\omega$, a family of dimension three. Hence
\[
2n-2\leq\dim\overline{\operatorname{pr}_2(I)}
\leq\dim\PP(A)\leq2n-2.
\]
Thus $\dim A=2n-1$, and rank-four bivectors are dense in $\PP(A)$.
It follows that every bivector in $A$ has rank at most four.

For $n\geq5$, the classification
\cite[Theorem~1.4]{dSP16p} gives either $A=U_0\wedge V$ for
a two-dimensional subspace $U_0$, or $n=5$ and
$A\subset\bigwedge^2H$ for a five-dimensional subspace $H$.
In the latter case, for general $U$ with $U\cap H=\mathbb Cx$,
\[
(U\wedge V)\cap\bigwedge^2H=x\wedge H.
\]
The incidence hypothesis forces $x\wedge H\subset A$ for general
$x\in H$, and hence $A=\bigwedge^2H$, contradicting $\dim A=9$.
Therefore $A=U_0\wedge V$. The converse follows from
Example~\ref{ex-tangentgrassmannian}.
\end{proof}

\begin{proposition}\label{prop-tangentgrassmannian}
For $n\geq5$, the projective tangent spaces to the Pl\"ucker embedded Grassmannian $\bG(1,n)$ form an absolutely maximal family of $(2n-2)$-planes intersecting in $3$-planes. They remain absolutely maximal after any linear embedding of the Pl\"ucker ambient space into a larger projective space.
\end{proposition}

\begin{proof}
Since the family of tangent planes to $\bG(1,n)$ is irreducible, the proposition follows immediately from  Lemmas \ref{lem-irrednonextend} and \ref{lem-grassmannian-transversals}  and Proposition \ref{prop-ambient-stability}.
\end{proof}

\begin{remark}
The bound $n\geq5$ in Proposition \ref{prop-tangentgrassmannian} is optimal. For $n=3,4$, the tangent family is properly contained in the full Grassmannian $\bG(4,5)$ and $\bG(6,9)$, respectively. In these two cases, the full Grassmannian is a family intersecting in $3$-planes.
\end{remark}

\begin{example}[Tangent spaces to Segre varieties]\label{ex-tangentsegre}
Let $E$ and $F$ have dimensions $a,b\geq2$, and consider
\[
\PP(E)\times\PP(F)\subset\PP(E\otimes F).
\]
Its vector tangent space at $([x],[y])$ is
\[
T_{x,y}=x\otimes F+E\otimes y,
\qquad\dim T_{x,y}=a+b-1.
\]
If $x_1,x_2$ and $y_1,y_2$ are both linearly independent pairs, then
\[
T_{x_1,y_1}\cap T_{x_2,y_2}
=\langle x_1\otimes y_2,\ x_2\otimes y_1\rangle.
\]
If the first factors agree and the second factors differ, the intersection is $x\otimes F$. If the second factors agree and the first factors differ, it is $E\otimes y$. Consequently the projective tangent spaces form a family of $(a+b-2)$-planes intersecting in lines, with general intersection exactly a line.
\end{example}

\begin{lemma}\label{lem-segre-transversals}
Let $\dim E=a\geq2$ and $\dim F=b\geq2$. The least possible dimension of a vector subspace $C\subset E\otimes F$ satisfying
\begin{equation}\label{eq-segre-transversal}
\dim\bigl(C\cap(x\otimes F+E\otimes y)\bigr)\geq2
\quad\text{for every }([x],[y])\in\PP(E)\times\PP(F)
\end{equation}
is
\[
\min\{a+b-1,2a,2b\}.
\]
If $a=b\geq3$, a subspace of this minimum dimension $2a-1$ satisfies \eqref{eq-segre-transversal} if and only if it is $x_0\otimes F+E\otimes y_0$ for some nonzero $x_0\in E$ and $y_0\in F$.
\end{lemma}

\begin{proof}
Set
\[
T_{x,y}=x\otimes F+E\otimes y,
\qquad
K_{x,y}=C\cap T_{x,y}.
\]
Every tensor in $T_{x,y}$ has rank at most two.

Suppose first that, for general $([x],[y])$, the space $K_{x,y}$
consists entirely of rank-one tensors. Since $\dim K_{x,y}\geq2$,
the usual description of linear spaces on the Segre variety shows that
$K_{x,y}$ has a common first factor or a common second factor.
Because $K_{x,y}\subset T_{x,y}$, these factors must be $x$ or $y$,
respectively. Hence, after possibly interchanging $E$ and $F$, we have
\[
\dim\bigl(C\cap(x\otimes F)\bigr)\geq2
\]
for general $[x]\in\PP(E)$. Choosing a basis
$x_1,\ldots,x_a$ of $E$ in this open set and using the direct sum
decomposition
\[
E\otimes F=\bigoplus_{i=1}^a x_i\otimes F,
\]
we obtain
\[
\dim C\geq2a.
\]
Similarly, the other possibility gives $\dim C\geq2b$.

We may therefore assume that $K_{x,y}$ contains rank-two tensors for
general $([x],[y])$. Consider the rank-two incidence
\[
I=
\left\{
([x],[y],[M]):
[M]\in\PP(K_{x,y}),\ \operatorname{rank}(M)=2
\right\}.
\]
It has dimension at least
\[
(a-1)+(b-1)+1=a+b-1.
\]
For a fixed rank-two tensor $M$, with two-dimensional supports
$E_M\subset E$ and $F_M\subset F$, the pairs $([x],[y])$ such that
$M\in T_{x,y}$ form a divisor of type $(1,1)$ in
\[
\PP(E_M)\times\PP(F_M)\cong\PP^1\times\PP^1,
\]
hence a curve. Thus the fibers of $I\to\PP(C)$ have dimension at most
one, and consequently
\[
\dim C\geq a+b-1.
\]
This proves the desired lower bound. The three bounds are attained by
the tangent spaces
\[
x_0\otimes F+E\otimes y_0,
\]
and by the two compression spaces
\[
E\otimes S_0,\qquad R_0\otimes F,
\]
where $\dim S_0=\dim R_0=2$.

Now assume $a=b\geq3$ and $\dim C=2a-1$. The rank-one case is
impossible, so the rank-two incidence dominates $\PP(C)$. Since the
rank-at-most-two locus is closed, every tensor in $C$ has rank at most
two. By \cite[Theorem~4(b)]{dSP-rectangular}, a $(2a-1)$-dimensional
square matrix space of upper rank two is either contained in a
two-row compression space, contained in a two-column compression
space, or is a $(1,1)$-compression space.

The first two possibilities are excluded by the incidence condition.
For instance, if
\[
C\subset R_0\otimes F,
\qquad \dim R_0=2,
\]
then for general $x\notin R_0$,
\[
C\cap T_{x,y}\subset R_0\otimes y.
\]
Since both sides have dimension at least two, equality forces
$R_0\otimes y\subset C$ for every $y$, and hence
$R_0\otimes F\subset C$, contradicting
$\dim C=2a-1<2a$. The column case is identical.

Therefore
\[
C=x_0\otimes F+E\otimes y_0,
\]
so $C$ is a tangent space to the Segre variety. Conversely, every
tangent space satisfies \eqref{eq-segre-transversal}.

\end{proof}

\begin{proposition}\label{prop-balanced-segre-tangents}
For $a\geq3$, the tangent spaces to the Segre embedding
\[
\PP^{a-1}\times\PP^{a-1}\subset\PP^{a^2-1}
\]
form an absolutely maximal family of $(2a-2)$-planes intersecting in lines. They remain absolutely maximal in every larger linearly embedded ambient projective space.
\end{proposition}

\begin{proof}
Since the family of tangent spaces to $\PP^{a-1}\times \PP^{a-1}$ forms a closed irreducible family, the proposition follows  from  Lemmas \ref{lem-irrednonextend}, \ref{lem-grassmannian-transversals}  and \ref{lem-segre-transversals}. 
\end{proof}

\begin{remark}\label{rem-unbalanced-segre-tangents}
For $a=2$, the Segre variety is a smooth quadric surface in $\PP^3$, so its tangent family is not maximal. This explains the restriction $a\geq3$ in Proposition~\ref{prop-balanced-segre-tangents}.

If $a> b$, the family of tangent spaces to the Segre embedding of $\PP^{a-1} \times \PP^{b-1}$ is extendable. Suppose $a>b\geq2$ and fix a two-dimensional subspace $R_0\subset E$. Since
$2b\leq a+b-1$, choose a vector subspace $C\subset E\otimes F$ of dimension $a+b-1$ containing $R_0\otimes F$. For every $x,y$,
\[
R_0\otimes y\subset C\cap T_{x,y},
\]
so $\PP(C)$ meets every tangent space in at least a line, but itself is not  a tangent space. Thus this family of  tangent spaces is extendable.

\end{remark}

\subsection{Finite non-extendable configurations}

\begin{example}[O'Grady's seven-plane configuration]\label{ex-ogrady}
Let $e_0,\ldots,e_6$ be a basis of $\CC^7$, and consider the following seven planes in $\PP^6$:
\[
\begin{aligned}
P_1&=\PP\langle e_0,e_1,e_2\rangle,&
P_2&=\PP\langle e_2,e_3,e_4\rangle,&
P_3&=\PP\langle e_0,e_4,e_5\rangle,\\
P_4&=\PP\langle e_1,e_3,e_5\rangle,&
P_5&=\PP\langle e_0,e_3,e_6\rangle,&
P_6&=\PP\langle e_1,e_4,e_6\rangle,\\
P_7&=\PP\langle e_2,e_5,e_6\rangle.&&&
\end{aligned}
\]
The triples indexing these planes are the lines of the Fano plane. In particular, any two of the seven planes intersect at exactly one coordinate point. O'Grady proves that this configuration is non-extendable. More generally, a finite non-extendable family of pairwise incident planes has span of dimension either five or six; in the latter case it is projectively equivalent to this configuration \cite[\S 2]{ogrady}. Since the configuration is reducible, it is not maximal.
\end{example}

\begin{example}[A configuration of twenty planes]\label{ex-maxsymp}
Donten-Bury, van Geemen, Kapustka, Kapustka and Wi\'{s}niewski construct a non-extendable family of twenty pairwise incident planes in $\PP^5$ \cite[Proposition 2.5 and Corollary 2.7]{DGKKW}. This attains O'Grady's upper bound for the cardinality of a finite non-extendable family of incident planes in $\PP^5$ \cite{ogrady}.

Here is a coordinate description. Let $e_0,\ldots,e_5$ be a basis of $\CC^6$, and consider the five perfect matchings
\[
(01)(23)(45),\quad
(02)(14)(35),\quad
(03)(15)(24),\quad
(04)(13)(25),\quad
(05)(12)(34).
\]
For each matching $(ij)(kl)(mn)$, take the four vector spaces
\[
W_{\epsilon}
=\left\langle
e_i+\epsilon_1e_j,\ e_k+\epsilon_2e_l,\ e_m+\epsilon_3e_n
\right\rangle,
\qquad
\epsilon_a\in\{1,-1\},\qquad
\epsilon_1\epsilon_2\epsilon_3=-1.
\]
Their projectivizations give twenty distinct planes.

The fact that these planes pairwise intersect is easy to check. The fact that this collection is non-extendable follows from \cite[Corollary 2.7]{DGKKW}.  Kapustka and Verra prove that this configuration is unique up to projective equivalence \cite[Theorems 1.3 and 9.1]{kv}. They also construct finite non-extendable configurations of every cardinality from eleven to twenty. Together with O'Grady's constructions of cardinalities ten through sixteen \cite{ogrady}, these provide examples of non-extendable families of intersecting planes in $\PP^5$ of every cardinality from ten to twenty.
\end{example}

\subsection{Exterior-algebra constructions}

Let $r\ge2$, let $V$ be a vector space of dimension $2r$, and choose a nonzero volume form $\operatorname{vol}:\bigwedge^{2r}V\longrightarrow\CC$. The middle exterior power has the nondegenerate bilinear pairing
\[
b(\alpha,\beta)=\operatorname{vol}(\alpha\wedge\beta),
\qquad
b(\beta,\alpha)=(-1)^r b(\alpha,\beta).
\]
Thus the pairing is alternating when $r$ is odd and symmetric when $r$ is even. For $U\in \Gr(r,V)$, let $u$ denote the corresponding point $\bigwedge^r U$ in the Pl\"ucker space. Then, we have
\begin{equation}\label{eq-isotropic}
    b(u,u')=0
\quad\Longleftrightarrow\quad
U\cap U'\ne0
\quad\Longleftrightarrow\quad
\PP(U)\cap\PP(U')\ne\varnothing.
\end{equation}

\begin{proposition}\label{prop-exterior-incidence}
Let $A\subset\bigwedge^rV$ be a totally isotropic vector subspace. Then
\[
Y_A:=\Gr(r,V)\cap\PP(A)
\]
parameterizes a pairwise intersecting family of $(r-1)$-planes in $\PP(V)$, possibly empty.

Conversely, if $Y\subset \Gr(r,V)$ is pairwise intersecting, the vector space $A_Y$ spanned by $Y$ in $\bigwedge^r V$ is totally isotropic. In particular, $Y$ is contained in $Y_A$ for some maximal totally isotropic subspace $A$.
\end{proposition}

\begin{proof}
The first claim follows from the equivalence in Equation \eqref{eq-isotropic}. For the converse, the pairing vanishes on every pair of Pl\"ucker vectors representing members of $Y$, including a vector paired with itself. By bilinearity it vanishes on $A_Y\times A_Y$. Over $\CC$, an isotropic subspace of a nondegenerate alternating  space extends to a maximal totally isotropic subspace.
\end{proof}

When $r=2s+1$ is odd, the maximal totally isotropic spaces are Lagrangian. Thus Proposition \ref{prop-exterior-incidence} includes the construction from Lagrangian subspaces of $\bigwedge^{2s+1}\CC^{4s+2}$. The case $r=3$ contains Example \ref{ex-maxsymp} and is closely related to EPW sextics; see \cite{ogrady,DGKKW}. When $r$ is even, we obtain a corresponding orthogonal construction. For $r=2$, its two types of maximal isotropic spaces give the familiar families of lines through a point and lines in a plane in $\PP^3$.

There is also a useful criterion for non-extendability. The equivalence in Equation \eqref{eq-isotropic} gives the exact formula
\begin{equation}\label{eq-exterior-polar}
\mathcal T_0(Y)=G\cap\PP(A_Y^{\perp}).
\end{equation}

\begin{corollary}\label{cor-exterior-nonextendable}
Suppose $A$ is maximal totally isotropic and $Y_A$ spans $\PP(A)$. Then $Y_A$ is non-extendable. If it is also irreducible, it is absolutely maximal.

Conversely, if $Y\subset G$ is a non-extendable intersecting family and $A$ is any maximal totally isotropic subspace containing $A_Y$, then $Y=Y_A$ as sets.
\end{corollary}

\begin{proof}
The dimension of a maximal isotropic subspace is half the dimension of $\bigwedge^rV$, and $A=A^\perp$. If $Y_A$ spans $\PP(A)$, formula \eqref{eq-exterior-polar} therefore gives $\mathcal T_0(Y_A)=Y_A$. Irreducibility then implies absolute maximality by Lemma \ref{lem-irrednonextend}.

For the converse, $Y\subset Y_A$ and $Y_A$ is intersecting, so every member of $Y_A$ is incident to every member of $Y$. Non-extendability gives $Y_A\subset Y$.
\end{proof}

\subsection{Containing families}\label{subsec-containing}

\begin{definition}
Let $Y\subset\bG(k,n)$ be a closed family of $k$-planes intersecting in $j$-planes. Fix a linear embedding $\PP^n\subseteq\PP^m$, and let $s>0$ satisfy $k+s\le m$. The \defi{containing family} is
\[
C_{s,m}(Y)
=\{W\in\bG(k+s,m):P\subset W\text{ for some }P\in Y\}.
\]
When $s=1$ and the ambient space is understood, we write $C(Y)=C_{1,m}(Y)$.
\end{definition}

\begin{lemma}\label{lem-containing-geometry}
The family $C_{s,m}(Y)$ is closed and intersects in $j$-planes. If $Y$ is nonempty and irreducible, then $C_{s,m}(Y)$ is irreducible. If, in addition, $m-n\ge s$, then
\[
\dim C_{s,m}(Y)=\dim Y+s(m-k-s).
\]
\end{lemma}

\begin{proof}
Two members of $C_{s,m}(Y)$ contain members of $Y$, whose intersection has dimension at least $j$. Hence, members of $C_{s,m}(Y)$ intersect in linear spaces of dimension at least $j$.

Consider
\[
\mathcal F=
\{(P,W)\in Y\times\bG(k+s,m):P\subset W\}.
\]
The first projection is a relative Grassmannian with fiber $\operatorname{Gr}(s,m-k)$, of dimension $s(m-k-s)$. In particular, $\mathcal F$ is irreducible and projective when $Y$ is irreducible and projective. Hence, $C_{s,m}(Y)$ is a projective family.

When $m-n\ge s$, a general extension $W$ of a fixed $P\subset\PP^n$ satisfies $W\cap\PP^n=P$. Thus the second projection is generically one-to-one. The dimension formula follows.
\end{proof}

\begin{lemma}\label{lem-containing}
Let $a,b>0$ and $k+a+b\le m$. Then
\[
C_{a,m}\bigl(C_{b,m}(Y)\bigr)=C_{a+b,m}(Y).
\]
\end{lemma}

\begin{proof}
A member of the left side contains a $(k+b)$-plane containing some $P\in Y$, and therefore belongs to the right side. Conversely, if a $(k+a+b)$-plane $W$ contains $P\in Y$, choose a $(k+b)$-plane between $P$ and $W$.
\end{proof}

\begin{remark}
The ambient space in Lemma \ref{lem-containing} is the same at both stages. If $n\le m'<m$, there is always an inclusion
\[
C_{1,m}\bigl(C_{1,m'}(Y)\bigr)\subseteq C_{2,m}(Y),
\]
but it need not be an equality. For example, if $Y$ consists of one $k$-plane $P\subset\PP^{m'}$ and $m-m'\ge2$, choose a $(k+2)$-plane $W$ with $W\cap\PP^{m'}=P$. It belongs to the right side but not the left side. When $m=m'+1$, equality holds because every such $W$ meets $\PP^{m'}$ in dimension at least $k+1$.
\end{remark}

The following elementary formula describes exactly which linear spaces meet every member of a containing family. We use the convention $\dim\varnothing=-1$.

\begin{lemma}\label{lem-containing-minimum}
Let $P$ be a $k$-plane and $\Lambda$ a $p$-plane in $\PP^m$, where $p=k+s\le m$. Then
\begin{equation}\label{eq-containing-minimum}
\min_{\substack{W\supset P\\ \dim W=p}}
\dim(\Lambda\cap W)
=\max\{\dim(\Lambda\cap P),\,2p-m\}.
\end{equation}
Consequently, if $m>2p-j$, a $p$-plane meets every member of $C_{s,m}(Y)$ in dimension at least $j$ if and only if it meets every member of $Y$ in dimension at least $j$.
\end{lemma}

\begin{proof}
Write $t=\dim(\Lambda\cap P)$, and use hats to denote the corresponding vector spaces. In the quotient of the ambient vector space by $\widehat P$, of dimension $m-k$, the image of $\widehat\Lambda$ has dimension $p-t$. A $p$-plane $W$ containing $P$ is determined by an $s$-dimensional subspace in this quotient. A general such subspace meets the image of $\widehat\Lambda$ in dimension
\[
\max\{0,\,s+(p-t)-(m-k)\}
=\max\{0,\,2p-m-t\}.
\]
Adding $\dim(\widehat\Lambda\cap\widehat P)=t+1$ and subtracting one gives \eqref{eq-containing-minimum}. The same expression is a lower bound for every $W$, so it is the minimum.

If $m>2p-j$, then $2p-m<j$. Formula \eqref{eq-containing-minimum} shows that $\Lambda$ meets every extension of a fixed $P$ in dimension at least $j$ precisely when $\dim(\Lambda\cap P)\ge j$. Apply this to every $P\in Y$.
\end{proof}

When it is useful to specify the ambient space, write
\[
\mathcal T^{j}_{p,m}(Z)
=\{\Lambda\in\bG(p,m):
\dim(\Lambda\cap P)\ge j\text{ for every }P\in Z\}.
\]
The last assertion of Lemma \ref{lem-containing-minimum} is the identity
\begin{equation}\label{eq-containing-polar}
\mathcal T^j_{k+s,m}\bigl(C_{s,m}(Y)\bigr)
=\mathcal T^j_{k+s,m}(Y),
\qquad m>2(k+s)-j.
\end{equation}

\begin{example}[A containing family that is not maximal]\label{ex-containingnotmaximal}
Let $Y$ be one connected component of the family of planes on a smooth quadric fourfold $Q\subset\PP^5$. By Proposition \ref{prop-quadricam}, $Y$ is absolutely maximal. Since $\dim Y=3$, Lemma \ref{lem-containing-geometry} gives
\[
\dim C_{1,6}(Y)=3+(6-2-1)=6.
\]
Every two $3$-planes in $\PP^6$ meet, whereas $\dim\bG(3,6)=12$. Thus $C_{1,6}(Y)$ is properly contained in the irreducible intersecting family $\bG(3,6)$ and is not maximal.
\end{example}

\begin{example}[Maximal families that are extendable]\label{ex-maxnotabsmax}
Let \(Y\) be one connected component of the family of planes on a smooth quadric fourfold $Q\subset\Omega\cong\PP^5$,
and embed \(\Omega\) linearly in \(\PP^m\), where \(m\ge7\). Set
\[
F=C_{1,m}(Y),\qquad B=\bG(3,\Omega).
\]
We claim that
\begin{equation}\label{eq-quadric-containing-polar}
\mathcal T(F)=F\cup B,
\qquad
\mathcal T(F\cup B)=F\cup B,
\end{equation}
where \(\mathcal T=\mathcal T^0_{3,m}\). In particular, \(F\) is maximal but extendable, while \(F\cup B\) is a reducible non-extendable intersecting family.

First, recall that no line in \(\Omega\) meets every member of \(Y\). 
Now let \(\Lambda\in\mathcal T(F)\). By Lemma~\ref{lem-containing-minimum}, \(\Lambda\) meets every plane of \(Y\). If \(\Lambda\not\subset\Omega\), then
\[
\dim(\Lambda\cap\Omega)\le2.
\]
Hence, \(\Lambda\cap\Omega\) is a plane meeting every member of \(Y\), so the absolute maximality of \(Y\) implies
\[
\Lambda\cap\Omega\in Y.
\]
Thus \(\Lambda\in F\). If instead \(\Lambda\subset\Omega\), then \(\Lambda\in B\). Conversely, every \(3\)-plane in \(\Omega\cong\PP^5\) meets every plane of \(Y\), and therefore every member of \(F\). Hence
\[
\mathcal T(F)=F\cup B.
\]

The union \(F\cup B\) is intersecting: \(F\) is intersecting, any two \(3\)-planes in \(\PP^5\) meet, and the cross-incidences follow from the preceding paragraph. Therefore
\[
F\cup B\subseteq\mathcal T(F\cup B).
\]
On the other hand, since \(F\subset F\cup B\),
\[
\mathcal T(F\cup B)\subseteq\mathcal T(F)=F\cup B.
\]
This proves the second equality in \eqref{eq-quadric-containing-polar}.

Finally, neither \(F\) nor \(B\) contains the other. Hence any irreducible intersecting family containing \(F\) is contained in
\[
\mathcal T(F)=F\cup B
\]
and, being irreducible and containing \(F\), must equal \(F\). Thus \(F\) is maximal. Since \(B\setminus F\neq\varnothing\), it is extendable.
\end{example}

\begin{proposition}\label{prop-containingmaximal}
Let $Y\subset\bG(k,n)$ be an absolutely maximal family of $k$-planes intersecting in $j$-planes. Suppose
\[
m>\max\{n,\,2k+2-j\},
\]
and suppose that no $(k-1)$-plane in $\PP^n$ meets every member of $Y$ in dimension at least $j$. Then $C_{1,m}(Y)$ is maximal among families of $(k+1)$-planes intersecting in $j$-planes.

If, in addition, every $(k+1)$-plane in $\PP^n$ meeting every member of $Y$ in dimension at least $j$ contains a member of $Y$, then $C_{1,m}(Y)$ is absolutely maximal.
\end{proposition}

\begin{proof}
Put $F=C_{1,m}(Y)$. By Lemma \ref{lem-containing-geometry}, $F$ is closed and irreducible. Let $\Lambda$ be a $(k+1)$-plane meeting every member of $F$ in dimension at least $j$. Lemma \ref{lem-containing-minimum} shows that $\Lambda$ meets every member of $Y$ in dimension at least $j$.

Suppose first that $\Lambda\not\subset\PP^n$, and put $\Omega=\Lambda\cap\PP^n$. Then $\dim\Omega\le k$, and $\Omega$ meets every member of $Y$ in dimension at least $j$. If $\dim\Omega<k$, enlarge $\Omega$ to a $(k-1)$-plane in $\PP^n$, contradicting the hypothesis. Consequently $\dim\Omega=k$. Non-extendability of $Y$ gives $\Omega\in Y$, and therefore $\Lambda\in F$.

Now let $Z$ be an irreducible $j$-intersecting family containing $F$. Since $m>n$, the family $F$ has members not contained in $\PP^n$. Hence the general member of $Z$ is not contained in $\PP^n$. Every member of $Z$ meets every member of $F$ in dimension at least $j$, so the preceding paragraph puts a dense open subset of $Z$ inside $F$. Closedness of $F$ gives $Z=F$, proving maximality.

Under the additional hypothesis, a competing $(k+1)$-plane $\Lambda\subset\PP^n$ also contains a member of $Y$, so it too belongs to $F$. Thus every $(k+1)$-plane meeting every member of $F$ in dimension at least $j$ belongs to $F$. The family is non-extendable, and hence absolutely maximal.
\end{proof}

\begin{corollary}\label{cor-containing-equal-extension}
Let $Y\subset\bG(k,n)$ be an absolutely maximal family intersecting in $j$-planes, and let $s\ge1$. If
\[
n>2k+s-j,
\]
then $C_{s,n+s}(Y)$ is maximal. In particular, if $n+1>2k+2-j$, then $C_{1,n+1}(Y)$ is maximal without any assumption about $(k-1)$-planes meeting every member of $Y$.

In this last case, $C_{1,n+1}(Y)$ is absolutely maximal if every $(k+1)$-plane in $\PP^n$ meeting every member of $Y$ in dimension at least $j$ contains a member of $Y$.
\end{corollary}

\begin{proof}
Put $m=n+s$, $p=k+s$ and $F=C_{s,m}(Y)$. The inequality in the statement is exactly $m>2p-j$. A $p$-plane in $\PP^m$ meets $\PP^n$ in dimension at least $k$, and the locus where this intersection has dimension exactly $k$ is open. By Lemma \ref{lem-containing-geometry}, this open locus meets $F$ densely.

Suppose an irreducible $j$-intersecting family $Z$ contains $F$. Its general member $\Lambda$ also satisfies $\dim(\Lambda\cap\PP^n)=k$. By Lemma \ref{lem-containing-minimum}, $\Lambda$ meets every member of $Y$ in dimension at least $j$. Hence the $k$-plane $\Lambda\cap\PP^n$ is a member of $Y$, by non-extendability. Thus the general member of $Z$ belongs to $F$. Since $F$ is closed, $Z=F$.

For $s=1$, a competing $(k+1)$-plane not contained in $\PP^n$ has intersection of dimension exactly $k$ with $\PP^n$, so the preceding argument puts it in $F$. A competing plane contained in $\PP^n$ belongs to $F$ by the additional hypothesis. Therefore $F$ is non-extendable, proving the last assertion.
\end{proof}

\section{Morin's Theorem}\label{sec-morin}
In this section, we give an adaptation of Morin's Theorem \cite{morin}. We follow Morin's original proof closely with some minor modifications to simplify certain arguments and references to more modern work. Since any two 2-planes in $\PP^4$ intersect, the problem of classifying intersecting 2-planes is interesting only when $n\geq 5$.

\begin{theorem}[Morin \cite{morin}]\label{thm-Morinmain}
Let $n\geq5$, and let $Y\subset\bG(2,n)$ be a maximal intersecting
family of planes. Then $Y$ is one of the following:
\begin{enumerate}
\item the family of all planes containing a fixed point;
\label{case-fixedPoint}
\item the family of all planes meeting a fixed plane in dimension
at least one;\label{case-meets2Plane}
\item the family of all planes contained in a fixed $\PP^4$;
\label{case-P4}
\item one connected component of the family of planes on a smooth
quadric fourfold in a linearly embedded $\PP^5$;
\label{case-quadricHyp}
\item the family of tangent planes to a Veronese surface in a linearly
embedded $\PP^5$;\label{case-VeroneseTangent}
\item the family of planes spanned by the conics on a Veronese surface
in a linearly embedded $\PP^5$.\label{case-VeroneseConic}
\end{enumerate}
All six families are absolutely maximal.
\end{theorem}

For the rest of this section, we prove Theorem \ref{thm-Morinmain}.
Proposition \ref{prop-schubert} proves that the first three families are absolutely maximal. Propositions \ref{prop-quadricam}, \ref{prop-tangent} and \ref{prop-veroneseintersect} prove that the families (4), (5) and (6) are absolutely maximal, respectively. Furthermore, these propositions show that  no line in $\PP^5$ intersects all the planes in the non-Schubert families. By Proposition \ref{prop-ambient-stability}, the non-Schubert families remain absolutely maximal in every linear inclusion of $\PP^5$ in $\PP^m$, for $m>5$. Hence, it remains to prove that there are no other maximal families of intersecting planes.

\subsection{Elementary reductions} Morin uses two key lemmas to prove the theorem. In this subsection, we introduce the first of these lemmas and derive its consequences. If $Y$ is a non-Schubert  irreducible family, then the key properties that we will derive are the following:
\begin{enumerate}
    \item Any two distinct members of $Y$ intersect in exactly a point.
    \item There is no line which meets every member of $Y$.
    \item The planes parameterized by $Y$ lie in a fixed $\PP^5$.
\end{enumerate}

\begin{lemma}[Morin's first lemma]\label{lem:MorinLemma1}
Let $P_1,\ldots,P_m$, with $m\geq3$, be planes any two of which meet
in exactly one point. Suppose that $P_i\cap\ell=\{q_i\}$ for a line
$\ell$, where the points $q_i$ are distinct. Then at least one of the following holds:
\begin{enumerate}
    \item all $P_i$ lie in a fixed $\PP^4$,
    \item all $P_i$ meet a fixed plane $\pi$, which contains $\ell$, in a line.
\end{enumerate}
\end{lemma}
\begin{proof}
Set $r=P_1\cap P_2$, $S=\langle P_1,P_2\rangle$, and
$\pi=\langle\ell,r\rangle$. Thus $$S\cong\PP^4, \quad 
\pi\cong\PP^2, \quad \mbox{and} \quad 
\langle\ell,P_1\rangle\cap\langle\ell,P_2\rangle=\pi.$$
If $P_i\not\subset S$, then $P_i\cap S$ is a line. This line lies in $\pi$ since it contains 
$q_i$, and the points $P_i\cap P_1$ and $P_i \cap P_2$ distinct from $q_i$. 

If all the $P_i$ are contained in $S$, the first alternative holds.
Otherwise fix $P_i$ not contained in $S$. For every $P_j\subset S$, the point
$P_i\cap P_j$ belongs to $P_i\cap\pi$ and differs from $q_j$,
because $q_i\neq q_j$. Together with $q_j$, it spans a line in
$P_j\cap\pi$. Hence, the second alternative follows.
\end{proof}

\begin{lemma}\label{lem-generalpt}
    If $Y$ is an irreducible non-Schubert family, then any two general members of $Y$ intersect in exactly a point.
\end{lemma}
\begin{proof}
    If two general members of $Y$ met in a line, then by upper semicontinuity, any two members of $Y$ would meet in at least a line. By Proposition \ref{prop-intersectk1}, $Y$ would parameterize planes containing a fixed line or contained in a $\PP^3$. Hence, $Y$ would be a Schubert family. 
\end{proof}

\begin{lemma}\label{lem-morin-line-transversal}
An irreducible intersecting family $Y$ of planes whose members all meet
a fixed line is a Schubert family.
\end{lemma}
\begin{proof}
Let $\ell$ be the fixed line. By Lemma \ref{lem-generalpt}, a general member of $Y$ meets $\ell$ at exactly
one point, and this point varies since $Y$ is not the Schubert family containing a fixed point.  Choose general members $A,B$ meeting $\ell$ at distinct points,
and set $S=\langle A,B\rangle$ and
$\pi=\langle\ell,A\cap B\rangle$. The proof of
Lemma~\ref{lem:MorinLemma1}, applied to $A,B$ and a general member $R$,
shows that either $R\subset S$ or $\dim(R\cap\pi)\geq1$.
These are closed conditions. Since $Y$ is irreducible, one holds
throughout $Y$, again making $Y$ a Schubert family.
\end{proof}

\begin{lemma}\label{lem-uniquepoint}
Any two distinct members of a non-Schubert  irreducible intersecting
family $Y$ of planes meet in exactly one point.
\end{lemma}
\begin{proof}
By Lemma \ref{lem-generalpt}, two general members meet in a point.
Suppose there are two distinct members $A,B \in Y$ such that  $A\cap B=\ell$ is a line. Let
$H=\langle A,B\rangle\cong\PP^3$. Every  $P \in Y$ either meets
$\ell$ or satisfies $\dim(P\cap H)\geq1$. Irreducibility forces one
of these closed conditions to hold throughout the family. The first
is impossible by Lemma~\ref{lem-morin-line-transversal}.

In the second case, a general member is not contained in $H$, so
$m_P=P\cap H$ is a line. If two general lines $m_P,m_Q$ meet, their
irreducible family consists of concurrent or coplanar lines. Accordingly,
all members of $Y$ contain a fixed point or meet a fixed plane in a
line, contradicting that $Y$ is not a Schubert family. Otherwise fix general $P$ and choose general
$Q$ with $m_P\cap m_Q=\varnothing$. The point $P\cap Q$ lies outside
$H$, and $Q$ is spanned by this point and $m_Q$. Hence
$Q\subset\langle H,P\rangle\cong\PP^4$. Since being contained in a $\PP^4$ is a closed condition,  all members of $Y$
lie in this $\PP^4$, contradicting that $Y$ is not a Schubert family.
\end{proof}

\begin{lemma}\label{lem-spanp5}
The members of a non-Schubert irreducible intersecting family $Y$ of
planes span a $\PP^5$.
\end{lemma}
\begin{proof}
Choose general members $P_1,P_2,P_3$, and write
$p_{ij}=P_i\cap P_j$. These three points are distinct, otherwise
the family would have a common point. By Lemma \ref{lem-morin-line-transversal}, they are noncollinear.
The plane $P_3$ meets $\langle P_1,P_2\rangle$ in a line and is not
contained in it, since the family is non-Schubert. Thus
$S=\langle P_1,P_2,P_3\rangle\cong\PP^5$. Set
$\pi=\langle p_{12},p_{13},p_{23}\rangle$.
The three hyperplanes $S_{ij}=\langle P_i,P_j\rangle$ of $S$
have intersection $\pi$. Indeed, if their intersection had dimension
three, it would contain both $P_1$ and $P_2$, contradicting
$\dim\langle P_1,P_2\rangle=4$.

If a general member $P$ were not contained in $S$, it would avoid
the three fixed points $p_{ij}$. Its intersections with $P_1,P_2,P_3$
would be distinct points on the line $P\cap S$. This line belongs
to each $S_{ij}$ and hence to $\pi$. This would imply
$\dim(P\cap\pi)\geq1$ for every member, contradicting
that $Y$ is not Schubert.  Thus all members lie in $S$.
\end{proof}

\subsection{Duality}\label{subsec-dualityM} Since the planes parameterized by a non-Schubert family lie in a $\PP^5$, we can use the duality developed in \S \ref{subsec-duality} to reduce the number of cases we need to consider. Observe that if we consider the families listed in Theorem \ref{thm-Morinmain} in $\PP^5$,  duality preserves the families (2) and (4) and interchanges the families (1) and (3) and the families (5) and (6). 

To see that duality interchanges the families (5) and (6), view the Veronese surface as $\nu_2(\PP(V)) \subset \PP(\Sym^2(V))$ for a three-dimensional vector space $V$. A conic in the Veronese surface is the image of a line $\PP(U)$, where $U = \ker(\ell)$ for a linear form $\ell \in V^*$. The linear span of the conic is $\PP (\Sym^2(U))$. Under the natural duality
$\PP(\Sym^2V)^*=\PP(\Sym^2V^*)$, we have
$\PP\bigl((\Sym^2U)^\perp\bigr)
=\PP(\ell V^*)$, where $\ell V^*$ denotes the quadratic forms divisible by $\ell$. Since  $\PP(\ell V^*)
=
T_{[\ell^2]}\nu_2(\PP(V^*))
$, the dual of the plane spanned by a conic on one Veronese surface
is a tangent plane to the dual Veronese surface. Since duality is an
involution, the families (5) and (6) are interchanged.

\subsection{Morin's Second Lemma}
We next introduce Morin's second lemma.

\begin{lemma}[Morin's second lemma]\label{lem:MorinLemma2}
Let $\mathcal F$ be a collection of planes such that any two distinct
members meet in exactly one point. Suppose that
$P_1\cap P_2=\{p\}$ and $Q_1\cap Q_2=\{q\}$ are distinct points
of a line $\ell$, and that $\ell$ is contained in neither
$\langle P_1,P_2\rangle$ nor $\langle Q_1,Q_2\rangle$.
There is at most one unordered pair $\{R_1,R_2\}$ of members such that
$R_1\cap R_2=\{r\}\subset\ell$, $r\notin\{p,q\}$, and
$\ell\not\subset\langle R_1,R_2\rangle$.
\end{lemma}
\begin{proof}
Write $S_{ij}=\langle P_i,Q_j\rangle$ and
$\pi_{ij}=\langle\ell,P_i\cap Q_j\rangle$.
The proof of Lemma~\ref{lem:MorinLemma1} shows that each $R_k$ either
lies in $S_{ij}$ or meets $\pi_{ij}$ in a line. For each $(i,j)$,
exactly one of $R_1,R_2$ lies in $S_{ij}$. If both did, their span
would equal $S_{ij}$, which contains $\ell$. If neither did, their
two distinct intersection lines with $\pi_{ij}$ would span
$\pi_{ij}$, again putting $\ell$ in their span.

The spaces $S_{i1},S_{i2}$ are distinct. Otherwise,  
$\langle Q_1,Q_2\rangle$ would contain $P_i$ and hence $\ell$.
Their intersection has dimension at most three and contains $P_i$;
therefore neither $R_k$ can lie in both, since it would then meet
$P_i$ in a line. The same argument applies to $S_{1j}$ and $S_{2j}$. After possibly
interchanging $R_1,R_2$, we obtain
\[
R_1\subset S_{11}\cap S_{22},\qquad
R_2\subset S_{12}\cap S_{21}.
\]
The two spaces $S_{11}$ and $S_{22}$ (respectively, $S_{12}$ and $S_{21}$) are also distinct. For example,
$S_{11}=S_{22}$ would contain $P_1,P_2$ and $q$, forcing
$\ell\subset\langle P_1,P_2\rangle$.
Therefore, the intersection $S_{11} \cap S_{22}$ has dimension at most three
and contains at most one member of $\mathcal F$, because distinct
members meet only in a point. This proves uniqueness.
\end{proof}

For future reference, we record the following corollary of the proof. 

\begin{corollary}\label{cor:Morin2}
In Lemma~\ref{lem:MorinLemma2}, any additional pair $\{R_1, R_2\}$ satisfies, after possibly 
interchanging its members,
\[
R_1\subset\langle P_1,Q_1\rangle\cap\langle P_2,Q_2\rangle,
\qquad
R_2\subset\langle P_1,Q_2\rangle\cap\langle P_2,Q_1\rangle.
\]
\end{corollary}

\subsection{Intersection loci}
For a fixed member $P$ of a non-Schubert  irreducible family $Y$, the
intersection map
\[
f_P:Y\setminus\{P\}\longrightarrow P,\qquad Q\longmapsto P\cap Q,
\]
is a morphism. Since $Y$ is irreducible, the closure of its image $C_P$ is irreducible. It is not a
point, since the family is not the Schubert family of , and it is not a line,
by Lemma~\ref{lem-morin-line-transversal}. Consequently $C_P$ is
either an irreducible plane curve of degree at least two or all of $P$.
The rest of the proof analyzes the possible cases when $Y \subset \bG(2,5)$ is a maximal non-Schubert family. Set $d= \dim(Y)$.

\begin{enumerate}
    \item First, we show that if $C_P$ is a curve and $d \geq 2$, then $\deg(C_P)=2$ and $Y$ is the family of planes intersecting a Veronese surface in a conic.
    \item Next, we analyze the case $C_P = P$. In this case, we first show that if $d \geq 3$, then $Y$ is the family of planes contained in a smooth quadric hypersurface.
    \item Next, when $C_P=P$ and $d =2$, then $Y$ is the family of planes tangent to a Veronese surface.
    \item The final step is to rule out the case $d=1$.
\end{enumerate}

\subsection{The case $C_P$ is a curve and $d \geq 2$}

\begin{lemma}\label{lem:surface}
Suppose $d\ge2$ and $C_P$ is a curve for general $P\in Y$. The curves
$C_P$ sweep out an irreducible surface $S\subset\PP^5$. Through a general
point of $S$ there is a $(d-1)$-dimensional family of members of $Y$.
\end{lemma}
\begin{proof}
Consider the intersection map
\[
 (Y\times Y)\setminus\Delta\longrightarrow\PP^5,
 \qquad (P,Q)\longmapsto P\cap Q,
\]
and let $S$ be the closure of its image. Let $J\subset S\times Y$ be the
closure of the image of $(P,Q)\mapsto(P\cap Q,P)$. Both $S$ and $J$ are
irreducible, and $\dim J=d+1$, since the general fiber of $J\to Y$ is
$C_P$.

For $p\in S$, set $Y_p=\{P\in Y:p\in P\}$. At a general point of $S$,
the fibers of $J\to S$ and of the intersection map are, respectively,
$Y_p$ and $(Y_p\times Y_p)\setminus\Delta$. Indeed, a point in the image
of the intersection map lies on at least two members of $Y$, and any
member containing that point can be paired with a different one.
Writing $e=\dim Y_p$ at a general point, the dimension formulas give
\[
 d+1=\dim S+e,\qquad 2d=\dim S+2e.
\]
Consequently $e=d-1$ and $\dim S=2$.
\end{proof}

We use the following theorem of Goldstein, which improves an earlier classification of Griffiths and Harris
\cite[Results 5.37 and 6.16--6.18]{griffithsharris}.

\begin{theorem}[Goldstein, \cite{goldstein}, Theorem~1.0]
\label{thm:defectivesecant}
Let $S\subset\PP^5$ be an irreducible projective surface. If its secant
variety has dimension at most $4$, then $S$ is contained in a hyperplane,
is a cone, or is a Veronese surface.
\end{theorem}

\begin{proposition}\label{prop-morin-conics}
If $d\ge2$ and $C_P$ is a curve for general $P\in Y$, then $d=2$ and
$Y$ consists of the planes spanned by the conics on a Veronese surface.
\end{proposition}
\begin{proof}
Let $S$ be the surface of Lemma~\ref{lem:surface}. The curves $C_P$ are
irreducible and nondegenerate in $P$, so different planes give different
curves. By Lemma \ref{lem-spanp5}, $S$ spans $\PP^5$.

Two general points of $S$ lie on one of the curves $C_P$. To see this,
fix a general point $p\in S$. The $(d-1)$-dimensional family of distinct
curves through $p$ has positive dimension. Its union is therefore dense
in the irreducible surface $S$, and contains a general second point.
There is at most one such curve through two distinct points, since
different members of $Y$ meet in only one point. The incidence of
triples $(p,q,P)$ with $p,q\in C_P$ has dimension $d+2$ and maps
generically one-to-one onto $S\times S$. Hence $d=2$. Every general
secant to $S$ lies in a member of $Y$, namely the plane of a curve
through its two endpoints. The union of these planes has dimension at
most $d+2=4$, so $\dim\operatorname{Sec}(S)\le4$.

Theorem~\ref{thm:defectivesecant} now applies. The hyperplane case is
excluded since  $S$ spans $\PP^5$. The cone case is excluded since otherwise $Y$ would be contained in the Schubert family of planes passing through the cone point. Hence, $S$ is a Veronese surface. Its irreducible plane curves are the
images of lines in $\PP^2$, and are therefore conics.  Thus $Y$ is contained in the two-dimensional family of conic
sections of the Veronese surface. This family is irreducible and intersecting, so maximality gives that $Y$ must be this family.
\end{proof}

\subsection{The case $C_P=P$ and $d\geq 3$}

Assume now that $C_P=P$ for general $P\in Y$. Let $X$ be the closure of the union of the planes parameterized by $Y$. We first show that $X$ is a hypersurface of degree $2$ or $3$.

\begin{lemma}\label{lem:deg2or3}
The variety $X$ is an irreducible hypersurface of degree $2$ or $3$ in
$\PP^5$. The family of members through a general point of $X$ has
dimension $d-2$.
\end{lemma}
\begin{proof}
The universal plane
\[
 \mathcal U_Y=\{(p,P)\in\PP^5\times Y:p\in P\}
\]
is irreducible of dimension $d+2$. Let $h$ be the dimension of the
general fiber of its evaluation map to $X$. A general pair $(p,P)$ in
$\mathcal U_Y$ consists of a general plane and a general point on it.
For such a pair, the fiber of the dominant map $f_P:Y\setminus\{P\}\to P$
over $p$ is $Y_p\setminus\{P\}$ and has dimension $h$. Thus
$d=h+2$, and
\[
 \dim X=(d+2)-h=4.
\]
The degree of $X$ is greater than $1$, since $Y$ is not the Schubert family of planes contained in a hyperplane.

Choose a general line $\ell\subset\PP^5$. By Bertini's Theorem, $\ell$ meets $X$ transversely in
$\deg (X)$ distinct smooth points, each lying in the open set where at
least two members of $Y$ pass through the point. At such a point $p$,
choose distinct members $P,Q\in Y_p$. Their span is a hyperplane and,
since both are contained in $X$, it equals $T_pX$. Transversality gives
$\ell\not\subset\langle P,Q\rangle$. Lemma~\ref{lem:MorinLemma2}
therefore bounds the number of points of $\ell\cap X$ by $3$.
\end{proof}

\begin{proposition}\label{prop-morin-quadric}
If $d\ge3$ and $C_P=P$ for general $P$, then $d=3$ and $Y$ is one
connected component of the family of planes on a smooth quadric
fourfold.
\end{proposition}
\begin{proof}
By Lemma~\ref{lem:deg2or3}, a positive-dimensional family of members
passes through a general point of $X$. If $\deg (X)=3$, choose a general
line and fix pairs of planes through two of its three intersection
points with $X$. At the third point there are infinitely many pairs,
all spanning its tangent hyperplane. This contradicts the uniqueness
assertion in Lemma~\ref{lem:MorinLemma2}. Hence $X$ is an irreducible
quadric.

If the quadric $X$ is singular, since $X$ is irreducible, its vertex is a point $p$ or a line $\ell$ or a plane $\pi$. In the first case, all the planes parameterized by $Y$ contain $p$, contradicting that $Y$ is a non-Schubert family. In the second case, all the planes intersect $\ell$, contrary to Lemma \ref{lem-morin-line-transversal}. In the third case, the family is contained in the Schubert family of planes intersecting $\pi$ in a line.

Thus $X$ is smooth. The planes contained in $X$ form two irreducible three-dimensional components of intersecting planes. The irreducibility and maximality of $Y$ force $Y$ to be one of these components.
\end{proof}

\begin{corollary}\label{cor-morin-dim3}
Every maximal non-Schubert intersecting family of dimension at least
$3$ is a component of the planes on a smooth quadric fourfold.
\end{corollary}
\begin{proof}
By Proposition~\ref{prop-morin-conics}, $C_P$ cannot be a curve. By Proposition~\ref{prop-morin-quadric}, if $C_P=P$ and $d\geq 3$, then $Y$ must be a component of the planes on a smooth quadric fourfold.
\end{proof}

\subsection{The Case $C_P=P$ and $d=2$}
In this case, we show that the family is the family of tangent planes to a Veronese surface in $\PP^5$.

\begin{proposition}\label{prop-morin-tangents}
Suppose $d=2$ and $C_P=P$ for general $P\in Y$. Then $Y$ is the family
of tangent planes to a Veronese surface.
\end{proposition}
\begin{proof}
For a general $P\in Y$ and a general line $\ell\subset P$, let
\[
 D_{P,\ell}=\overline{f_P^{-1}(\ell)}\subset Y.
\]
The map $f_P$ is dominant and generically finite. Bertini's theorem,
applied on the closure of its graph, shows that $D_{P,\ell}$ is an
irreducible curve for general $\ell$. Its planes meet $\ell$ in points
that vary along $\ell$.

Lemma~\ref{lem:MorinLemma1}, applied to general finite subsets of this
curve, gives two possibilities: the planes of $D_{P,\ell}$ lie in a
hyperplane, or they all meet a plane $A_{P,\ell}\supset\ell$ in a line.
These alternatives can be considered for a general pair $(P,\ell)$ in
the irreducible four-dimensional space of lines in members of $Y$.

\smallskip
\noindent\emph{First possibility: $D_{P,\ell}$ spans at most a hyperplane.}
For fixed general $P$, any two general members $Q,R\in Y$ belong to
$D_{P,\ell}$ for the line joining $f_P(Q)$ and $f_P(R)$. Consequently
the hyperplane $\langle Q,R\rangle$ contains a curve of members of $Y$.
After dualizing in $\PP^5$, a general pair of members of $Y^*$ meets at
a point lying on a positive-dimensional family of members of $Y^*$.
Thus the intersection map on a general member of $Y^*$ has
positive-dimensional general fiber and a curve as image. The image
cannot be a point, since duality preserves being non-Schubert.
Proposition~\ref{prop-morin-conics} shows that $Y^*$ is the family of
 planes spanned by conics on a Veronese surface. Duality (\S \ref{subsec-dualityM}) identifies $Y$ with the tangent planes to the Veronese surface.

\smallskip
\noindent\emph{Second possibility: $D_{P,\ell}$ spans $\PP^5$.}
In this case $A_{P,\ell}$ is unique. Indeed, two distinct such planes
would meet along $\ell$. For a general $R\in D_{P,\ell}$, its
intersection lines with these planes would be distinct, since
$R\cap\ell$ is a point. They would force $R$ to lie in the $3$-space
spanned by the two planes, contradicting the span of $D_{P,\ell}$.
The construction is algebraic: for suitable general $R_1,R_2$ in the
curve, the proof of Lemma~\ref{lem:MorinLemma1} gives
\[
 A_{P,\ell}=\langle\ell,R_1\cap R_2\rangle,
\]
and uniqueness makes this expression independent of the choices.
Let $Z\subset\bG(2,5)$ be the irreducible closure of the resulting
family of auxiliary planes.

We verify the incidence and dimension assertions needed to use this
family. First, $A_{P,\ell}\subset X$: the lines
$R\cap A_{P,\ell}$, for $R\in D_{P,\ell}$, are infinitely many distinct
lines, since distinct members of $Y$ cannot contain the same line.
They sweep out $A_{P,\ell}$. Conversely, the auxiliary planes contain
the general lines of every general $P\in Y$. Hence their closed union
is exactly $X$.

Second, $Z$ is pairwise intersecting. Fix general $P,Q\in Y$ and a
general line $m\subset Q$ avoiding $P\cap Q$. Then $P$ does not belong
to $D_{Q,m}$, so $f_P$ is defined on this projective curve. For general
$m$ the curve meets the open set where $f_P$ is quasi-finite; it is
therefore not contracted. Its image is a projective curve in $P$.
A general line $\ell\subset P$ meets this image, and can be chosen to
avoid $f_P(Q)$. Thus there exists
\[
 R\in D_{P,\ell}\cap D_{Q,m},\qquad R\ne P,Q.
\]
Both auxiliary planes meet $R$ in lines. Those lines meet inside $R$,
so the auxiliary planes intersect. We conclude that every pair of planes in $Z\times Z$ intersect.

Third, $\dim Z\ge3$. An auxiliary plane $A$ is not a member of $Y$,
since it meets a curve of members in lines. For a fixed such $A$, the
closed locus
\[
 E_A=\{P\in Y:\dim(P\cap A)\ge1\}
\]
has dimension at most $1$. Otherwise it equals $Y$, making $Y$
a Schubert family. In the fiber of $(P,\ell)\mapsto A_{P,\ell}$ over $A$, the
line is necessarily $\ell=P\cap A$. The fiber therefore has dimension
at most $1$, whereas the parameter space of $(P,\ell)$ has dimension
$4$.

Finally, $Z$ is not a Schubert family. It cannot consist of planes in a fixed
hyperplane, since it sweeps out the nondegenerate hypersurface $X$.
If every auxiliary plane met a fixed plane $\pi$ in a line, then each
general $\ell\subset P$ would meet $\pi$: the lines $\ell$ and
$A_{P,\ell}\cap\pi$ meet inside $A_{P,\ell}$. This forces every general
$P$ to meet $\pi$ in a line, making $Y$ a Schubert family.

Suppose instead that all auxiliary planes contain a fixed point $v$.
A general $P\in Y$ avoids $v$, since otherwise a general line
$\ell\subset P$ would give $A_{P,\ell}=P$, which has already been
excluded. Fix such a $P$ and project from $v$. Two distinct general
members $P,R\in Y$ have distinct projected planes since equality would put
$P$ and $R$ in a $3$-space and force them to meet in a line.
For a general pair $(\ell,R)$ with $R\in D_{P,\ell}$, the line
$R\cap A_{P,\ell}$ projects onto the image of $\ell$, since
$A_{P,\ell}=\langle v,\ell\rangle$. Thus the projected intersection
of $P$ and $R$ is precisely that line and determines $\ell$ uniquely.
This is impossible since the incidence of such $(\ell,R)$ has dimension
$3$, while the space of $R$'s has dimension $2$. 

Choose a maximal irreducible intersecting family containing $Z$. It
is not a Schubert family and has dimension at least $3$, so
Corollary~\ref{cor-morin-dim3} puts it on a smooth quadric fourfold.
Since $Z$ sweeps out $X$, the hypersurface $X$ is that quadric. The
original irreducible family $Y$ is consequently contained in one of
its two three-dimensional components of planes. This contradicts
the maximality of the two-dimensional family $Y$.

We conclude that $Y$ must be the tangent planes to a Veronese surface in $\PP^5$.
\end{proof}

\subsection{Excluding one-dimensional maximal families}

It remains to exclude maximal families of dimension one. 

\begin{lemma}\label{lem:planes}
Let $H\cong\PP^4$ be a hyperplane in $\PP^5$, and let
$P_1,P_2,P_3\subset H$ be distinct planes with
$P_i\cap P_j=\{p\}$ for $i\neq j$. There is a smooth rational family
$\mathcal R\cong\PP^1$ of planes in $H$ containing $P_1,P_2,P_3$
such that every plane meeting $P_1,P_2,P_3$ meets every member of
$\mathcal R$.
Consequently, if $P_1,P_2,P_3$ belong to an intersecting family $Y$,
then $\mathcal R\subseteq\mathcal T_0^{(2)}(Y)$.
\end{lemma}
\begin{proof}
Project $H$ from $p$. The images of the $P_i$ are three skew lines
in $\PP^3$, which belong to one ruling of a unique smooth quadric
surface. Let $Q\subset H$ be its cone with vertex $p$, and let
$\mathcal R$ be the corresponding ruling by planes.

Let $A$ be a plane meeting the three $P_i$. If $A\subset H$, then
$A$ meets every plane in $H$. Otherwise $A\cap H$ is a line $m$.
If $p\in m$, the assertion is again immediate. If $p\notin m$,
then $m$ meets the three $P_i$ in distinct points. Its projection
meets the three skew lines, hence is a line of the opposite ruling
of the quadric surface. Thus $m$ meets every member of $\mathcal R$.
Finally, the argument applies to every $A\in\mathcal T_0(Y)$,
which gives the asserted inclusion in $\mathcal T_0^{(2)}(Y)$.
\end{proof}

\begin{lemma}\label{lem:quadric}
Suppose that $Y\subset\bG(2,5)$ is a non-Schubert maximal family
of dimension one. For a general $P\in Y$, there are no two distinct
members $Q,R\in Y\setminus\{P\}$ such that $P,Q,R$ meet pairwise
at the same point and span a hyperplane.
\end{lemma}
\begin{proof}
Otherwise, an irreducible component $B$ of the algebraic locus of such
triples dominates $Y$ through its first projection. The rulings supplied
by Lemma~\ref{lem:planes} form an algebraic family over a dense open
subset of $B$. Its total space is irreducible.  The fibers are the
specified $\PP^1$-rulings, with the first member of the triple marking
the ruling. Let $Z$ be the closure of its image in the Grassmannian.
Then $Z$ is irreducible, contains $Y$, and is intersecting because
$Z\subseteq\mathcal T_0^{(2)}(Y)$. If $\dim Z=1$, each of its ruling
curves equals $Z=Y$, so all members of $Y$ pass through the vertex of
one such cone. This makes $Y$ a Schubert family. Otherwise $Z$ is a strictly larger irreducible intersecting family, contradicting the maximality of $Y$.
\end{proof}

\begin{proposition}\label{prop-morin-no-curves}
There is no one-dimensional maximal irreducible family of intersecting
planes in $\PP^5$.
\end{proposition}
\begin{proof}
Suppose that \(Y\) is a one-dimensional maximal family. Since the
Schubert families have larger dimension, \(Y\) is non-Schubert, and
Lemma~\ref{lem-uniquepoint} shows that distinct members meet in a point.
For general \(P\in Y\), the locus $C_P$ is an irreducible plane curve of degree
\(\delta\geq2\). The curves \(C_P\) sweep out an irreducible
nondegenerate surface \(S\subset\PP^5\).

\medskip\noindent\emph{The conic case.}
Assume first that \(\delta=2\). On a resolution
\(\rho:\widetilde S\to S\), let \(C\) be the class of the strict
transform of a general \(C_P\) and let
\(H=\rho^*\mathcal O_S(1)\). Two general members meet, so \(C^2\geq1\).
Since
\[
H\cdot C=2,\qquad H^2=\deg S\geq4,
\]
the Hodge index theorem gives
\[
4=(H\cdot C)^2\geq H^2C^2\geq4.
\]
Thus \(\deg S=4\) and \(H\equiv2C\). By the classification of surfaces
of minimal degree (see \cite{eisenbud-harris-minimal}), \(S\) is either a Veronese surface or a rational
normal scroll (possibly a cone). The latter is impossible because a
ruling line \(F\) satisfies \(H\cdot F=1\), whereas \(H\equiv2C\).
Hence \(S\) is a Veronese surface, and \(Y\) is contained in the
two-dimensional family of its conic planes, contradicting maximality.

We may therefore assume \(\delta\geq3\). Let \(r\) be the number of
members of \(Y\) through a general point of \(S\); this number is
finite.

\medskip\noindent\emph{The case \(r\geq3\).}
Fix general \(P\in Y\) and a general line \(\ell\subset P\).
Applying Lemma~\ref{lem:MorinLemma2} to the planes through the
\(\delta\) points of \(\ell\cap C_P\) gives
\[
(\delta-2)\binom{r-1}{2}\leq1.
\]
Hence, $\delta=3,\ r=3$.

Write \(P_1,P_2\), \(Q_1,Q_2\), and \(R_1,R_2\) for the two other
members through the three points of \(\ell\cap C_P\). By
Corollary~\ref{cor:Morin2}, after relabeling,
\[
H_{ij}=\langle P_i,Q_j\rangle,\qquad
R_1\subset H_{11}\cap H_{22},\quad
R_2\subset H_{12}\cap H_{21}.
\]
For a general \(\Lambda\in Y\), the four lines \(H_{ij}\cap\Lambda\)
form a complete quadrilateral. Thus the three lines joining the
opposite vertices
\[
p_1p_2,\qquad q_1q_2,\qquad r_1r_2
\]
are not concurrent.

On the other hand, the same configuration shows that the hyperplane
spanned by two general members contains a third member. Choose
\(\Delta\in Y\setminus\{P,\Lambda\}\) inside
\(\langle P,\Lambda\rangle\), and set \(o=\Lambda\cap\Delta\).
For a general \(a\in C_P\), let \(A,B\) be the other two members
through \(a\). Their intersections with \(\langle P,\Lambda\rangle\)
are two lines through \(a\); the plane they span meets both
\(\Lambda\) and \(\Delta\) in lines through \(o\). Hence the line
joining \(A\cap\Lambda\) and \(B\cap\Lambda\) passes through \(o\).
Applying this to the three points of \(\ell\cap C_P\) makes
\(p_1p_2,q_1q_2,r_1r_2\) concurrent, leading to a contradiction.

\medskip\noindent\emph{The case \(r=2\).}
Let \(P\in Y\) and \(\ell\subset P\) be general, and let
\(Q_1,\ldots,Q_\delta\) be the other members through
\(\ell\cap C_P\). By Lemma~\ref{lem:MorinLemma1}, either the \(Q_i\)
lie in a hyperplane, or there is a plane \(\pi_{P,\ell}\supset\ell\)
meeting every \(Q_i\) in a line.

The first alternative is impossible.  After dualizing in \(\PP^5\),
it produces a  curve with at least three members
through a general intersection point, a case already excluded.
Thus the second alternative holds for general \((P,\ell)\).
The plane \(\pi_{P,\ell}\) is unique, and the resulting rational map
\[
(P,\ell)\longmapsto\pi_{P,\ell}
\]
is generically finite. Its image therefore has irreducible closure
\(Z\subset\bG(2,5)\) of dimension three.

We claim that \(Z\) is intersecting. Let general \(P,P'\in Y\) meet at
\(p\). The association between the pencils of lines through \(p\) in
\(P\) and \(P'\) is birational, hence projective. Consequently, the
planes \(\pi_{P,\ell}\) arising from either pencil form one ruling of a
quadric threefold cone in
\[
\langle P,P'\rangle\cong\PP^4.
\]
Now take general \(\pi=\pi_{P,\ell}\) and
\(\pi'=\pi_{P',\ell'}\). Choosing three of the points
\(Q_i\cap P'\) and applying the same pencil construction produces
three planes in the ruling through a general point of \(\ell'\), each
meeting \(\pi\). Lemma~\ref{lem:planes} then implies that \(\pi\)
meets the entire ruling, and in particular \(\pi'\). Hence \(Z\) is
intersecting.

Moreover, \(Z\) is not a Schubert family. Indeed, any of the three
Schubert possibilities would force, respectively, the planes of \(Y\)
to lie in a hyperplane, to meet a fixed plane in a line, or to pass
through a fixed point.  Each of these possibilities contradicts the fact that  \(Y\) is not Schubert.

Let \(\widetilde Z\) be a maximal irreducible intersecting family
containing \(Z\). By Corollary~\ref{cor-morin-dim3},
\(\widetilde Z\) is one ruling of a smooth quadric fourfold \(Q\).
Every \(P\in Y\) is swept out by lines contained in planes of \(Z\),
so \(P\subset Q\). Thus \(Y\) is contained in the other ruling of
planes on \(Q\), contradicting maximality.

Therefore no one-dimensional maximal family of intersecting planes in
\(\PP^5\) exists.

\end{proof}

\subsection{Conclusion}

\begin{proof}[Proof of Theorem~\ref{thm-Morinmain}]
By Lemma \ref{lem-projective}, a maximal family is positive-dimensional. If $Y$ is a Schubert family, maximality identifies it with one of the first
three families in the statement.

Otherwise Lemmas~\ref{lem-uniquepoint} and~\ref{lem-spanp5} put $Y$
in a fixed $\PP^5$, with every two distinct members meeting in exactly
one point.  Proposition
\ref{prop-morin-no-curves} excludes dimension one families. For a general
$P\in Y$, the intersection locus $C_P$ is either a curve or the
whole plane. Proposition~\ref{prop-morin-conics} treats the curve
case, and Propositions~\ref{prop-morin-quadric} and
\ref{prop-morin-tangents} treat the whole-plane case according as
$\dim Y\geq3$ or $\dim Y=2$. The absolute maximality of these three families in any ambient projective space was observed at the beginning of the proof. This concludes the proof of Morin's Theorem.
\end{proof}

\begin{remark}
    The dimensions of the 6 families in Theorem \ref{thm-Morinmain} are $$2n-4, \quad n, \quad 6, \quad 3, \quad 2, \quad 2$$ in order. Since any family is contained in a maximal family, we conclude that any non-Schubert family of intersecting planes has dimension at most $3$. 
\end{remark}

\section{Families of $k$-planes intersecting in $(k-2)$-planes}
\label{sec-kk2}

Let $k\geq3$ and $n>k+2$. In this section, we recall Morin's classification of maximal families of $k$-planes that intersect in $(k-2)$-planes \cite{morin2}.

\begin{theorem}\label{thm-intersectingk2}
Let $k\geq3$ and $n>k+2$. Every maximal family
$Y\subset\bG(k,n)$ intersecting in $(k-2)$-planes is one of the
following:
\begin{enumerate}
\item all $k$-planes containing a fixed $(k-2)$-plane;
\item all $k$-planes meeting a fixed $k$-plane in dimension at least
$k-1$;
\item all $k$-planes contained in a fixed $(k+2)$-plane;
\item one connected component of the family of $k$-planes on a
rank-six quadric hypersurface in a linearly embedded $\PP^{k+3}$;
\item the joins $\langle A,P\rangle$, where $A$ is a fixed
$(k-3)$-plane disjoint from a $\PP^5$ and $P$ runs through the
tangent planes to a Veronese surface in that $\PP^5$;
\item the joins $\langle A,P\rangle$, with the same notation, where
$P$ runs through the planes spanned by conics on a Veronese surface.
\end{enumerate}
All six families are absolutely maximal. In the last three cases their
common intersection is a $(k-3)$-plane, and their span is a
$(k+3)$-plane. These three families remain absolutely maximal in
every larger ambient projective space.
\end{theorem}

The next lemma discusses the effect of taking a cone on non-extendable and absolutely maximal families.

\begin{lemma}\label{lem-cone-nonextendable}
Let $b\geq2$ and $N\geq2b$, and let
$\mathcal F\subset\bG(b,N)$ be a non-extendable family such that
any two distinct members intersect in exactly one point.
Let $a\geq1$, and let $A\cong\PP^{a-1}$ be disjoint from the
supporting $\PP^N$. Then
\[
A*\mathcal F=\{\langle A,P\rangle:P\in\mathcal F\}
\]
is a non-extendable family of $(a+b)$-planes intersecting in
$a$-planes in $\PP^{N+a}$ and in every
larger ambient space. If $\mathcal F$ is irreducible, then
$A*\mathcal F$ is absolutely maximal.
\end{lemma}
\begin{proof}
First, no $(b-1)$-plane meets every member of $\mathcal F$.
Otherwise every $b$-plane containing it would meet every member of $\mathcal F$ and hence belong to $\mathcal F$. Two distinct such members can be chosen
with intersection dimension $b-1\geq1$, contrary to our assumptions.

Express the ambient space as
$\PP(R\oplus V)$, where $\dim R=a$, $\PP(R)=A$, and
$\PP(V)=\PP^N$. A member of $\mathcal F$ is $\PP(U)$ with
$\dim U=b+1$. Let $L$ be a vector subspace of dimension $a+b+1$
in any larger ambient vector space, and suppose
\[
\dim\bigl(L\cap(R\oplus U)\bigr)\geq a+1
\qquad\text{for every }\PP(U)\in\mathcal F.
\]
Set $C=L\cap(R\oplus V)$, let $B\subset V$ be its image, and
write $\dim(C\cap R)=a-h$. The quotient map gives
\[
\dim B\leq b+h+1,\qquad
\dim(B\cap U)\geq h+1\quad\text{for every }\PP(U)\in\mathcal F.
\]
In particular $0\leq h\leq b$.

If $h\geq1$, enlarge $B$ to a subspace $B_0\subset V$ of vector
dimension $b+h+1$; this is possible since $N+1\geq2b+1$.
Every $(b+1)$-dimensional $D\subset B_0$ meets every $U$
nontrivially, because
\[
\dim(D\cap U)\geq(b+1)+(h+1)-(b+h+1)=1.
\]
Non-extendability would put every $b$-plane in $\PP(B_0)$ in
$\mathcal F$. Since $h\geq1$ and $b\geq2$, two of these planes
can be chosen to intersect in dimension $b-1\geq1$, a contradiction.

Thus $h=0$. The space $B$ meets every $U$ and has dimension at
most $b+1$. The absence of a common $(b-1)$-plane transversal forces
$\dim B=b+1$, and non-extendability gives $\PP(B)\in\mathcal F$.
Finally, $\dim C=a+b+1=\dim L$ and $R\subset C$, so
$L=C=R\oplus B$. This proves non-extendability in every ambient
space. The cone family is isomorphic to $\mathcal F$, and distinct
members intersect in dimension $a$. Furthermore, if the family is irreducible, Lemma \ref{lem-irrednonextend} implies absolute maximality.
\end{proof}

\begin{remark}
The assumption $b\geq2$ is necessary. All lines in $\PP^2$ form a
non-extendable intersecting family, but their cones from a point are
the planes through that point in $\PP^3$. This is a proper subfamily
of the $1$-intersecting family of all planes in $\PP^3$.
\end{remark}

\begin{proof}[Proof of Theorem~\ref{thm-intersectingk2}]
Since the Schubert families are covered in cases (1)-(3), we may assume that $Y$ is not a Schubert family. Two general members of $Y$ then meet in dimension exactly $k-2$. Otherwise, by Proposition \ref{prop-intersectk1}, $Y$ would be a Schubert family.

For general $P\in Y$, define its \emph{intersection span}
\[
Z_P=\left\langle P\cap Q:Q\in Y\text{ general}\right\rangle\subseteq P.
\]
Its dimension $k'$ is constant on a dense open subset of $Y$, and
$k-2\leq k'\leq k$. The map $P\mapsto Z_P$ is algebraic on a dense
open subset.

Suppose first that $k'<k$, and let $Z\subset\bG(k',n)$ be the
closure of the image. For general $P,Q\in Y$, the $(k-2)$-plane
$P\cap Q$ lies in $Z_P\cap Z_Q$. Thus $Z$ is an irreducible
$(k-2)$-intersecting family. Its containing family of $k$-planes is
closed and irreducible and  $(k-2)$-intersecting. It contains $Y$, so the maximality of $Y$ gives $Y=C_{k-k',n}(Z)$.
If $k'=k-2$, all members of $Z$ coincide, giving case (1).
If $k'=k-1$, Proposition \ref{prop-intersectk1} says that the
members of $Z$ either contain a fixed $(k-2)$-plane or lie in a
fixed $k$-plane. The corresponding containing family lies in the
Schubert family of case (1) or (2). 

Consequently $Z_P=P$. Three general intersections $P\cap Q_i$
span $P$.  The first intersection has dimension $k-2$, and each additional general
intersection increases the span until it is $P$. Fix three general
members $Q_1,Q_2,Q_3$. For general $P$,
\[
P=\langle P\cap Q_1,P\cap Q_2,P\cap Q_3\rangle
\subseteq\langle Q_1,Q_2,Q_3\rangle.
\]
The first two $Q_i$ span a $(k+2)$-plane. The two distinct
$(k-2)$-planes $Q_3\cap Q_1$ and $Q_3\cap Q_2$ span at least a
$(k-1)$-plane inside $Q_3\cap\langle Q_1,Q_2\rangle$.
Adding $Q_3$ therefore increases the span by at most one. Since being contained in a linear space is a closed condition, every member of $Y$ is contained in a fixed space of dimension at most
$k+3$. If the span had dimension at most $k+2$, $Y$ would be
a Schubert family. Hence its span is exactly $S\cong\PP^{k+3}$.

Duality in $S$ sends $k$-planes to planes, and the identity
\[
\dim(P^\perp\cap Q^\perp)=\dim(P\cap Q)-k+2
\]
shows that it sends $Y$ to an intersecting plane family $Y^*$.
The family $Y^*$ is maximal and 
Morin's theorem applies.  Thus $Y^*$ is one of the three non-Schubert
Morin families in a $\PP^5\subset S^*$.

Taking annihilators shows that every member of $Y$ contains the
$(k-3)$-plane $A=(\PP^5)^\perp$. In the quotient by $A$, the
family is the plane dual of the corresponding Morin family.
Plane duality preserves the quadric type and exchanges the tangent
Veronese and conic-plane types. 
Therefore these are exactly cases
(4)--(6). In case (4), the join with $A$ is a rank-six quadric in
$\PP^{k+3}$, with vertex $A$. Every $k$-plane on this quadric contains its vertex and the two components are therefore
precisely the cones over the families of  planes contained in a smooth quadric four-fold.

The Schubert families are absolutely maximal by Proposition \ref{prop-schubert}. The three non-Schubert  families of planes in Theorem \ref{thm-Morinmain} are
irreducible and non-extendable, and distinct members intersect in a point.
Lemma~\ref{lem-cone-nonextendable}, with $a=k-2$ and $b=2$,
proves absolute maximality of their cones in all larger ambient spaces. The theorem follows.
\end{proof}

\begin{remark}
Every irreducible family of $k$-planes intersecting in $(k-2)$-planes
is contained in one of the six families of
Theorem~\ref{thm-intersectingk2}. The dimensions of the maximal
families, in the order listed, are
\[
2(n-k),\qquad n,\qquad2(k+1),\qquad3,\qquad2,\qquad2.
\]  
Every non-Schubert irreducible family has dimension at most three,
has common intersection exactly a $(k-3)$-plane, and spans a
$(k+3)$-plane.
\end{remark}

\begin{example}\label{ex-finite-coned-configurations}
The irreducibility hypothesis in Theorem \ref{thm-intersectingk2} cannot be dropped. O'Grady's seven
coordinate planes in $\PP^6$ form a non-extendable family, and any
two meet in exactly one point \cite[\S 2]{ogrady}. Their joins with
a disjoint $(k-3)$-plane give seven non-extendable $k$-planes in
$\PP^{k+4}$, any two of which meet in a $(k-2)$-plane, by
Lemma~\ref{lem-cone-nonextendable}. These finite reducible families
remain non-extendable in larger ambient spaces, but are not maximal.
\end{example}

\section{Higher-dimensional analogues}\label{sec-higherdim}
In this section, we prove higher dimensional analogues of Morin's Theorem. We preserve the notation for containing families introduced in \S \ref{subsec-containing}.

Throughout this section, let $Y\subset\bG(k,n)$ be a closed and irreducible family such that two general members of $Y$ meet in exactly a $j$-plane, where $0\le j<k$.
In particular $n\ge2k-j$.  For a general $P\in Y$, set
\[
E_P=\left\langle P\cap Q:
Q\in Y,\ \dim(P\cap Q)=j\right\rangle\subset P.
\]
Its dimension $t$ is constant for general $P$.
We say that $Y$ has \emph{full intersection span} when $t=k$.

\begin{lemma}\label{lem-intersection-span-reduction}
If $t<k$, there is a closed irreducible family
$B\subset\bG(t,n)$ whose general members meet in exactly a $j$-plane,
such that
\[
Y\subset C_{k-t,n}(B).
\]
If $Y$ is maximal among $j$-intersecting irreducible families, then
equality holds.
\end{lemma}
\begin{proof}
The space $E_P$ is spanned by at most $t-j+1$ intersections with general members of $Y$.  Fixing $t-j+1$ general members of $Y$, 
the map  $P\mapsto E_P$ defines a rational map from $Y$ to 
$\bG(t,n)$. Let $B$
be the closure of its image.

For general $P,Q\in Y$, one has
\[
P\cap Q\subset E_P\cap E_Q\subset P\cap Q,
\]
so the three spaces are equal. Thus two general members of $B$ meet
in a $j$-plane. Hence,  $B$ is an irreducible family of $t$-planes intersecting in $j$-planes. Since $P$ contains $E_P$, we conclude that  $Y\subset C_{k-t,n}(B)$. Since $Y$ is maximal, we must have equality.
\end{proof}

\subsection{The actual spanning sequence}

For general $P,Q_1,\ldots,Q_s\in Y$, define
\begin{equation}\label{eq-actual-spanning-sequence}
m_s=\dim\left\langle P\cap Q_1,\ldots,P\cap Q_s\right\rangle.
\end{equation}
Set $h_0=0$ and $h_s=m_s+1$ for $s\ge1$.

\begin{lemma}\label{lem-spanning-sequence}
Suppose that $Y$ has full intersection span. Then there is a least $s$
with $m_s=k$, and
\[
m_1=j,\qquad m_1<m_2<\cdots<m_s=k,\qquad s\le k-j+1.
\]
Moreover, the positive increments $h_i-h_{i-1}$ are nonincreasing.
\end{lemma}
\begin{proof}
We have $m_1=j$ by assumption. Since $Y$ has full intersection span, adding the span with the intersection with a new general member of $Y$ increases the dimension of the span by at least one until $m_i=k$.
Hence, $s \leq k-j+1$.

For the last assertion, take the spans of the first $i$ and the last
$i$ members of a general $(i+1)$-tuple of intersection spaces in $P$.
Their common subspace contains the span of the middle $i-1$ members.
The dimension formula for the sum of two vector subspaces gives
$2h_i\ge h_{i-1}+h_{i+1}$. This inequality is still valid for $i=1$ since $h_2\le2h_1$.
\end{proof}

\begin{remark}\label{rem-no-inclusion-exclusion}
Dimensions of multiple intersections do not determine dimensions of
spans by inclusion--exclusion. For example, three distinct lines
through a point can span a plane or a $3$-space, although all their
pairwise and triple intersections have the same dimension in the two
configurations. 
\end{remark}

\begin{theorem}\label{thm-full-intersection-span}
Suppose that $Y$ has full intersection span, and let $s$ be the least
index with $m_s=k$. Let $\PP^N$ be the span of all members of $Y$.
Then
\begin{align}
N&\le k+\sum_{i=1}^{s-1}(k-m_i)
\le k+\frac{(k-j)(k-j+1)}2,
\label{eq-ambient-span-bound}\\
\dim Y&\le(k+1)(k-j).
\label{eq-full-span-dimension-bound}
\end{align}
\end{theorem}
\begin{proof}
Fix general members $\Lambda_1,\ldots,\Lambda_s$ of $Y$.
Their span contains a general member $P$, since
$P\cap\Lambda_1,\ldots,P\cap\Lambda_s$ span $P$. Hence, it contains every member of $Y$. When $\Lambda_{i+1}$ is added
to the span of the first $i$ members, its intersection with that span
contains
\[
\left\langle\Lambda_{i+1}\cap\Lambda_1,\ldots,
\Lambda_{i+1}\cap\Lambda_i\right\rangle,
\]
which has dimension $m_i$. Thus the ambient span increases by at most
$k-m_i$. This proves the first inequality in
\eqref{eq-ambient-span-bound}. Since $m_i\ge j+i-1$ and
$s\le k-j+1$, summing these inequalities gives the second.

For the dimension estimate, use vector spaces for this paragraph.
Set $K=k+1$, $a=j+1$, and $r=k-j$. For a general $P\in Y$, write
\[
\Omega_i=P\cap\Lambda_i,\qquad
H_i=\Omega_1+\cdots+\Omega_i,\qquad H_0=0,
\]
where the same symbols now denote the corresponding vector subspaces.
Thus $\dim H_i=h_i$ and $h_s=K$. The tuple
$(\Omega_1,\ldots,\Omega_s)$ determines $P=\PP(H_s)$, so the map
from $Y$ to the product of the corresponding Grassmannians is
generically injective.

Given the first $i-1$ spaces, every admissible $\Omega_i$ must contain
the known subspace
\[
H_{i-1}\cap\Lambda_i=H_{i-1}\cap\Omega_i.
\]
Its vector dimension is $h_{i-1}+a-h_i$. The space of $a$-dimensional
subspaces of the fixed $K$-dimensional $\Lambda_i$ containing it has
dimension
\[
\bigl(a-(h_{i-1}+a-h_i)\bigr)(K-a)
=(h_i-h_{i-1})r.
\]
This bounds the fibers at the $i$th stage, on the open set where all
the prescribed dimensions are constant. Summing these fiber bounds
telescopes:
\[
\dim Y\le\sum_{i=1}^s(h_i-h_{i-1})r
=Kr=(k+1)(k-j).
\]
\end{proof}

\begin{corollary}\label{cor-high-dimensional-reduction}
Let $Y\subset\bG(k,n)$ be maximal and generically $j$-intersecting.
If
\[
\dim Y>(k+1)(k-j)
\quad\text{or}\quad
\dim\langle\textstyle\bigcup_{P\in Y}P\rangle
>k+\frac{(k-j)(k-j+1)}2,
\]
then $Y=C_{k-t,n}(B)$ for an irreducible $j$-intersecting family of
$t$-planes with $j\le t<k$.
\end{corollary}
\begin{proof}
Theorem~\ref{thm-full-intersection-span} excludes the possibility that $Y$ has full intersection
span, so Lemma~\ref{lem-intersection-span-reduction} applies.
\end{proof}

\begin{theorem}\label{thm-highdimintersect}
Let $Y$ be a maximal intersecting family of $k$-planes whose general
members meet at a point. Then either $Y$ is the containing family of
an intersecting family of $t$-planes for some $t<k$, or the members of
$Y$ span a $\PP^N$ with
\[
N\le\frac{k(k+3)}2,
\qquad \dim Y\le k(k+1).
\]
\end{theorem}
\begin{proof}
Apply the preceding results with $j=0$. In the full-span case,
$m_i=i-1$ for $1\le i\le k+1$, so $s=k+1$.
\end{proof}

\begin{corollary}\label{cor-large-three-planes}
Let $Y\subset\bG(3,n)$ be maximal, with general members meeting at a
point. If the span of its members has dimension greater than $9$, or
if $\dim Y>12$, then
\[
Y=C_{1,n}(M),
\]
where $M$ is one of the maximal families of intersecting planes in
Morin's theorem.
\end{corollary}
\begin{proof}
Theorem~\ref{thm-highdimintersect} writes
$Y=C_{3-t,n}(B)$ for an intersecting family of $t$-planes with
$t\le2$. The family $C_{2-t,n}(B)$ of planes is irreducible and
intersecting. Enlarge it to a maximal such family $M$ and apply
Morin's theorem. Since containing constructions in a fixed ambient
space satisfy $C_a(C_b(B))=C_{a+b}(B)$, one has
$Y\subset C_{1,n}(M)$. The latter is irreducible and intersecting,
so maximality gives equality. This argument includes $t=0$ and $t=1$.
\end{proof}

\subsection{A sharp global dimension bound}

The reduction can be iterated even when the intermediate families are
not maximal. This gives a dimension bound for every irreducible family.

\begin{theorem}\label{thm-global-intersection-dimension}
Let $Y\subset\bG(k,n)$ be a closed irreducible family whose general
members meet in exactly a $j$-plane. Then
\begin{equation}\label{eq-global-dimension-bound}
\dim Y\le(k-j)\max\{n-k,k+1\}.
\end{equation}
Both upper bounds are attained--the family of $k$-planes containing a fixed
$j$-plane has dimension $(k-j)(n-k)$, and the family of all $k$-planes
in a fixed $\PP^{2k-j}$ has dimension $(k+1)(k-j)$.

If $n>2k+1$, equality in \eqref{eq-global-dimension-bound} holds only
for the first family. If $n<2k+1$, it holds only for the second family.
\end{theorem}
\begin{proof}
Iterate Lemma~\ref{lem-intersection-span-reduction} whenever the
intersection span is proper. The dimensions of the members strictly
decrease, while their general intersection dimension remains $j$.
The process terminates at a family $B\subset\bG(t,n)$ with $j\le t\le k$,
where either $t=j$ and $B$ is a single point, or $B$ has full
intersection span. We conclude that
\[
Y\subset C_{k-t,n}(B).
\]
If $t=j$, then $\dim B=0$. Otherwise
Theorem~\ref{thm-full-intersection-span} bounds $\dim B$.
In either case, we get
\[
\dim Y\le(t+1)(t-j)+(k-t)(n-k).
\]
Set $r=k-j$ and $u=t-j$. The right side is
\[
r(n-k)+u\bigl(j+u+1-(n-k)\bigr),\qquad 0\le u\le r.
\]
This is a strictly convex quadratic in $u$, so its maximum occurs at
an endpoint. The endpoint values are $r(n-k)$ and $r(k+1)$, which
proves the bound. The two Schubert families attain them.

If $n>2k+1$, the first endpoint is strictly larger. Equality therefore
forces $u=0$, so $Y$ is contained in the family of all $k$-planes
through a fixed $j$-plane. Since the dimensions are equal and the families are irreducible, we conclude that $Y$ is the family of $k$-planes containing a fixed $j$-plane.

For $2k-j<n<2k+1$, duality interchanges
\[
(k,j)\longmapsto(k^*,j^*)=(n-k-1,n-2k+j-1).
\]
Then $j^*\ge0$, $k^*-j^*=k-j$, and $n>2k^*+1$, this the preceding discussion applies. Dualizing
back gives all $k$-planes in a fixed $\PP^{2k-j}$. At the boundary
$n=2k-j$, the dimension bound is the dimension of the full
Grassmannian, so equality forces $Y=\bG(k,n)$ directly.
\end{proof}

\begin{remark}\label{rem-characteristic-free-bounds}
The results in this section, with the exception of Corollary \ref{cor-large-three-planes} which uses Morin's classification, use only linear algebra, generic ranks and the dimension of the Grassmannian. Hence, they are valid over an algebraically closed field of any characteristic. 
\end{remark}

\begin{example}
\label{ex-coned-veronese-ambient}
Set $r=k-j$. Choose vector spaces $L,V$ with
$\dim L=j$ and $\dim V=r+1$, and set $E=L\oplus\Sym^2V$.
For $[u]\in\PP(V)$, let
\[
P_u=\PP(L\oplus uV)\subset\PP(E).
\]
This is the family obtained by joining the tangent $r$-planes of the
quadratic Veronese variety with the fixed vertex $\PP(L)$. For independent $u,v$,
\[
P_u\cap P_v=\PP(L\oplus\langle uv\rangle),
\]
which has dimension $j$. For fixed $u$, these intersections span
$P_u$, and the whole family spans $\PP(E)$. Its ambient dimension is
\[
\dim\PP(E)=j+\binom{r+2}{2}-1
=k+\frac{(k-j)(k-j+1)}2.
\]
Thus the bound on the ambient dimension in Theorem~\ref{thm-full-intersection-span}
is sharp. 
\end{example}

\section{Clustered families}\label{sec-clustered}

Clustered families were introduced in \cite{crclustered}. We keep the
ambient projective space fixed and write $B_i=C_{i,n}(B)$, with $B_0=B$.
We assume that all the families in this section are nonempty, closed, and reduced.

\begin{definition}\label{def-clustered}
Let $B\subset\bG(k,n)$ be irreducible, with $k<n$. We call $B$
\emph{$j$-clustered} if
\[
\operatorname{codim}_{\bG(k+1,n)}B_1
=\operatorname{codim}_{\bG(k,n)}B-j.
\]
Equivalently, the general fiber of
\[
\{(P,V):P\in B,\ P\subset V\}\longrightarrow B_1
\]
has dimension $k+1-j$ (see \cite[\S 3]{crclustered}).
\end{definition}

We recall the following elementary lemma.

\begin{lemma}\label{lem-maximal-line-family}
Let $F$ be an irreducible family of lines and let $X$ be the closure of the union of the lines parameterized by $F$. If $\dim(X)=r$, then 
$\dim (F) \leq 2r-2$, with equality only if $X= \PP^r$ and $F$ is the family of all the lines in $\PP^r$.
\end{lemma}
\begin{proof}
At a general smooth point $x\in X$, the lines of $F$ through $x$ are
determined by their tangent directions in $\PP(T_xX)$ and therefore form
a family of dimension at most $r-1$. The universal line over $F$ has
dimension $\dim F+1$, proving the inequality $\dim(F) \leq 2r-2$. In the case of equality, the lines sweep out $\PP(T_xX)$. Hence, the closure of their union is the embedded tangent $\PP^r$ at
$x$, which is therefore contained in $X$. Since $X$ is irreducible of
dimension $r$, it equals that linear space. Finally, the closed family
$F\subset\bG(1,r)$ has the full dimension $2r-2$, so it is the whole
Grassmannian.
\end{proof}

\begin{theorem}\label{thm-successive-clustering}
Let $k\leq n-2$ and $1\leq j\leq k+1$. Suppose that
$B\subset\bG(k,n)$ is irreducible and that both $B$ and $B_1$ are
$j$-clustered. Then there is a closed irreducible family
$\Gamma\subset\bG(j-1,n)$ such that
\[
B=C_{k-j+1,n}(\Gamma).
\]
Moreover, a general member of $B_2$ contains only finitely many members
of $\Gamma$, and
\[
\dim\Gamma
=j(n-k)-\operatorname{codim}_{\bG(k,n)}B.
\]
Conversely, both $B$ and $B_1$ are $j$-clustered when 
$B=C_{k-j+1,n}(\Gamma)$ for an irreducible $\Gamma$ such that a general
member of $C_{k-j+3,n}(\Gamma)$ contains only finitely many members of
$\Gamma$.
\end{theorem}
\begin{proof}
Set $b=\dim B$. Since $B$ and $B_1$ are $j$-clustered, we have 
\[
\dim B_1=b+n-2k-2+j,
\qquad
\dim B_2=b+2n-4k-6+2j.
\]
The incidence correspondence parameterizing pairs $(P,W)$ with $P\in B$, $P\subset W$, and
$\dim W=k+2$ is an irreducible Grassmannian-bundle over $B$, of
dimension $b+2(n-k-2)$. Consequently, for general $W\in B_2$,
\[
B_W:=\{P\in B:P\subset W\}
\quad\text{has pure dimension }2(k+1-j).
\]
Similarly,
\[
(B_1)_W:=\{V\in B_1:V\subset W\}
\quad\text{has pure dimension }k+2-j.
\]
Here and below we restrict to a nonempty open subset $O\subset B_2$
on which these generic fiber statements hold.

Let $A$ be an irreducible component of $B_W$, for $W\in O$.
Under duality in $W\cong\PP^{k+2}$, its $k$-planes become a family
of lines of dimension $2(k+1-j)$. Their union is dual to the containing
family of $A$ in $W$, so has dimension at most $k+2-j$, because this
containing family is contained in $(B_1)_W$.
Lemma~\ref{lem-maximal-line-family} forces equality and identifies
the union with a linear $\PP^{k+2-j}$. Dualizing back, there is a
unique $(j-1)$-plane $\Lambda$ such that
\[
A=\{P\in\bG(k,W):\Lambda\subset P\}.
\]
Thus $B_W$ is a finite union of these Schubert families, and $(B_1)_W$
is the corresponding union of the families of hyperplanes of $W$
containing their centers. For $j\leq k$, this is \cite[Theorem~3.9(3)]{crclustered}. The argument also covers the case $j=k+1$.

Consider the incidence correspondence
\[
S=\left\{(\Lambda,W):
\begin{array}{l}
\Lambda\subset W,\quad\dim\Lambda=j-1,\quad\dim W=k+2,\\
\text{every $k$-plane $P$ with $\Lambda\subset P\subset W$ lies in $B$}
\end{array}\right\}.
\]
The image of $S$ under the second projection lies in $B_2$, and over $O$ its fibers are precisely
the finitely many centers just constructed. Choose an irreducible
component $T\subset S$ dominating $B_2$. Then
$\dim T=\dim B_2$.

The incidence correspondence
\[
D_T=\{(\Lambda,W,V):(\Lambda,W)\in T,
\ \Lambda\subset V\subset W,\ \dim V=k+1\}
\]
is irreducible of dimension $\dim B_2+k+2-j$. Its map to the incidence
of pairs $(V,W)$ with $V\in B_1$ and $V\subset W$ is generically finite. Since they both have the same dimension and the target is irreducible, the map is dominant.

Now form the irreducible projective correspondence
\[
K_T=\{(\Lambda,W,V,W'):(\Lambda,W,V)\in D_T,
\ V\subset W',\ \dim W'=k+2\}.
\]
For a general point of $K_T$, both $W$ and $W'$ belong to $O$.
Indeed, the preceding dominance makes $V$ general in $B_1$, and $W'$
is a general extension of $V$. Every $k$-plane between $\Lambda$ and
$V$ belongs to $B_{W'}$. This irreducible family lies in one component
of $B_{W'}$, whose center we denote by $\Lambda'$. Taking the
intersection of all its members gives $\Lambda'\subseteq\Lambda$.
The two centers have the same dimension, so $\Lambda'=\Lambda$.
Thus $(\Lambda,W')\in S$ for a general point of $K_T$, and hence for
every point since this is a closed condition.

The image of $K_T\to S$, $(\Lambda,W,V,W')\mapsto(\Lambda,W')$, is
closed and irreducible. It contains $T$ by taking $W'=W$, so it equals
$T$, since $T$ is an irreducible component of $S$.

Let $\Gamma$ be the image of $T$ in $\bG(j-1,n)$. Fix
$\Lambda\in\Gamma$. Starting from any $(\Lambda,W)\in T$, the preceding
correspondence allows one to replace a single basis vector of $W/\Lambda$
arbitrarily. The Grassmannian of $(k+2)$-planes containing $\Lambda$ is
connected by such replacements. Hence
\[
(\Lambda,W')\in T
\quad\text{for every $(k+2)$-plane $W'\supset\Lambda$}.
\]
Every $k$-plane containing $\Lambda$ is contained in such a $W'$, so it
belongs to $B$. This proves $C_{k-j+1,n}(\Gamma)\subseteq B$.

For the reverse inclusion, consider
\[
E_T=\{(\Lambda,W,P):(\Lambda,W)\in T,
\ \Lambda\subset P\subset W,\ \dim P=k\}.
\]
Its map to the incidence of $(P,W)$ with $P\in B$, $P\subset W$ is
generically finite and its dimension is
$\dim B_2+2(k+1-j)=b+2(n-k-2)$, equal to that of the irreducible target.
It is therefore surjective. Every member of $B$ contains a member of
$\Gamma$, proving equality. The family $\Gamma$ is closed and
irreducible because it is the image of the projective irreducible
variety $T$. Since $T$ contains every pair $(\Lambda,W)$ with
$\Lambda\in\Gamma$ and $\Lambda\subset W$, its finite fibers over
$O$ give the asserted finiteness of the centers in a general $W$.

Finally, finiteness of the centers in a general member of $B_2$
passes to general members of $B$ and $B_1$ through the flag incidences.
It gives, for $i=0,1,2$,
\[
\dim B_i=\dim\Gamma+(k+i+1-j)(n-k-i),
\]
by the Grassmann bundle parametrizing a center and a containing
$(k+i)$-plane. Therefore
\[
\operatorname{codim}_{\bG(k+i,n)} B_i
=j(n-k-i)-\dim\Gamma.
\]
These formulas prove the dimension assertion and also the converse.
\end{proof}

\begin{remark}
The theorem implies
\[
2j\leq\operatorname{codim}_{\bG(k,n)}B \leq j(n-k).
\]
The first inequality follows from $\operatorname{codim}B_2=\epsilon-2j$, and equality in the second holds precisely for a fixed center.
\end{remark}

\begin{example}\label{ex-fixed-center-clustered}
Let $\Lambda\cong\PP^{j-1}$ be a fixed linear space, and let $B$ consist of all
$k$-planes containing $\Lambda$. Its successive containing families
satisfy
\[
\operatorname{codim}_{\bG(k+s,n)}C_{s,n}(B)=j(n-k-s)
\]
as long as they are not the full Grassmannian. Thus, in this range, every containing family is $j$ clustered.
\end{example}

\begin{example}\label{ex-moving-centers-clustered}
Let $n\geq k+3$ and $1\leq j\leq k+1$. Fix a $(j-2)$-plane $A$
and an irreducible nondegenerate curve $C$ in a complementary
$\PP^{n-j+1}$. When $j=1$, set $A=\varnothing$. Set
\[
\Gamma=\{\langle A,p\rangle:p\in C\},
\qquad B=C_{k-j+1,n}(\Gamma).
\]
A $(k+2)$-plane containing a member of $\Gamma$ contains $A$.
After projection from $A$, it becomes a proper linear subspace of
$\PP^{n-j+1}$, which meets $C$ in only finitely many points.
The converse in Theorem~\ref{thm-successive-clustering} therefore
applies: both $B$ and $B_1$ are $j$-clustered, and
\[
\operatorname{codim}B=j(n-k)-1.
\]
For $j=1$, this is simply the family of $k$-planes meeting $C$.
\end{example}

\begin{example}\label{ex-one-clustering-insufficient}
Let $H\cong\PP^3$ be a hyperplane in $\PP^4$, choose $p\notin H$, and
equip the four-dimensional vector space underlying $H$ with a
nondegenerate alternating form. Let $B$ consist of the planes
$\langle p,\ell\rangle$ where $\ell\subset H$ is an isotropic line (see \cite[Example~3.5]{crclustered}). The isotropic lines form a three-dimensional irreducible family, so
$B\subset\bG(2,4)$ has codimension three. Every $3$-plane through $p$
contains a member of $B$, since every three-dimensional vector subspace
contains an isotropic two-dimensional subspace. Therefore $B_1$ is the
family of $3$-planes through $p$, of codimension one. Thus $B$ is
$2$-clustered, whereas $B_1$ is $1$-clustered. The family $B$ is not the containing family of a family of lines.
Indeed, if every plane through a line $L$ belonged to $B$, then every
such plane would contain $p$, forcing $p\in L$. Set $q=L\cap H$.
The same condition would force every line through $q$ in $H$ to be
isotropic, contrary to the nondegeneracy of the alternating form.
\end{example}

\bibliographystyle{plain}

\begin{thebibliography}{ABCH}


\bibitem[Be06]{beauville}
A. Beauville, “Vector bundles and theta functions on curves of genus 2 and 3,” Amer. J. Math. 128 (2006), 607–618

\bibitem[Bo91]{borel}
A. Borel, Linear Algebraic Groups, Springer-Verlag, Graduate Texts in Mathematics 126, 1991.


\bibitem[C11a]{coskun:rigid}
I. Coskun, Rigid and non-smoothable Schubert cycles, J. Diﬀerential Geom. 87 no.3 (2011), 493--514.

\bibitem[C11b]{coskun:og}
I. Coskun, Restriction varieties and geometric branching rules, Adv. Math. 228 no.4 (2011), 2441--2502.

\bibitem[CR22]{crclustered}
I. Coskun and E. Riedl, Clustered families and applications to Lang-type conjectures, Proc. Lond. Math. Soc., 125 no. 6 (2022), 1353–1376.

\bibitem[dSP13]{dSP-rectangular}
C.~de Seguins Pazzis,
\emph{The classification of large spaces of matrices with bounded rank},
preprint, \href{https://arxiv.org/abs/1004.0298v3}{arXiv:1004.0298v3}
(2013). 

\bibitem[dSP16a]{dSP16p}
C. de Seguins Pazzis, Large spaces of symmetric or alternating matrices with bounded rank, Linear Algebra Appl. 508 (2016), 146--189.

\bibitem[dSP16b]{dSP16}
C. de Seguins Pazzis, Affine spaces of symmetric or alternating matrices with bounded rank,  Linear Algebra Appl., 504 (2016), 503--558.



\bibitem[DGKKW17]{DGKKW}
M. Donten-Bury, B. van Geemen, G. Kapustka, M. Kapustka, J. A. Wi\'{s}niewski, A very special EPW sextic and two IHS fourfolds, Geom. Topol. 21 (2017), 1179--1230.


\bibitem[EH87]{eisenbud-harris-minimal}
D. Eisenbud and J. Harris, On varieties of minimal degree (a centennial account),
Algebraic geometry, Bowdoin, 1985 (Brunswick, Maine, 1985),
Proc. Sympos. Pure Math. 46, Part~1,
Amer. Math. Soc., Providence, RI, 1987, 3--13.

\bibitem[Fl62]{flanders}
H. Flanders, On spaces of linear transformations with bounded rank, J. London Math. Soc. 37 (1962), 10--16.

\bibitem[Go85]{goldstein}
N. J. Goldstein, Degenerate secant varieties and a problem on matrices, Pacific J. Math. 119 (1985),
no. 1, 115--124.

\bibitem[GH79]{griffithsharris}
P. A. Griffiths and J. D. Harris, Algebraic geometry and local differential geometry, Ann. Sci. \'{E}cole
Norm. Sup. (4) 12 (1979), no. 3, 355--452.

\bibitem[KV22]{kv}
G. Kapustka and A. Verra, “On Morin configurations of higher length,” IMRN 2022, no. 1, 727–772

\bibitem[K74]{kleiman}
S. L. Kleiman, The transversality of a general translate, Compos. Math., 28 no. 3 (1974), 287--297.





\bibitem[M30]{morin}
U. Morin, Sui sistemi di piani a due a due incidenti, Atti del Reale Istituto Veneto di Scienze, Lettere ed Arti LXXXIX, 1930,  907--926.

\bibitem[M42]{morin2}
U. Morin, Su sistemi di $S_k$ a due a due incidenti e sulla generazione proiettiva di alcune variet\`a{} algebriche, Ist. Veneto Sci. Lett. Arti. Parte II. Cl. Sci. Mat. Nat. {\bf 101} (1942), 183--196.

\bibitem[O12]{ogrady}
K. G. O'Grady, Pairwise incident planes and hyperk\"{a}hler four-folds,  A celebration of algebraic geometry, Clay Math. Proc., 18, 553--566, Amer. Math. Soc., Providence, RI, 2013.


\end{thebibliography}

\end{document}